\documentclass[a4paper,12pt]{article}
\usepackage[utf8]{inputenc}
\usepackage{lineno,url}
\usepackage{amsmath}
\usepackage{amssymb}
\usepackage{verbatim}
\usepackage{bm}
\usepackage{psfrag}
\usepackage{bm,upgreek}
\usepackage{color}
\usepackage{subcaption}
\usepackage[left=1.9cm,right=1.9cm,top=2cm,bottom=2cm]{geometry}
\usepackage[demo]{graphicx} 
\graphicspath{ {./figures/} }
\usepackage{hyperref}
\hypersetup{
    colorlinks=true,
    linkcolor=blue,   
    citecolor=blue!70!black,   
    urlcolor=blue     
}
\usepackage{siunitx}
\usepackage[section]{placeins}

\def\d{\textrm{d}}

\usepackage[dvipsnames]{xcolor}
\newcommand*\gf[1]{\textcolor{RoyalBlue}{\textbf{*Gary: #1*}}}

\newcommand*\rdp[1]{\textcolor{RedOrange}{\textbf{*Riccardo: #1*}}}

\title{
Metastable dynamics of space debris from spectral analysis of transfer operators: a preliminary study}

\author{Anna Maria Cherubini$^{1}$\thanks{\textbf{Author for correspondence:} \texttt{anna.cherubini@unisalento.it}}, Riccardo De Pascalis$^{1}$\thanks{\texttt{riccardo.depascalis@unisalento.it}}, Gary Froyland$^{2}\thanks{\texttt{g.froyland@unsw.edu.au}}$ 
\\ \footnotesize{$^\text{1}$Dipartimento di Matematica e Fisica \lq\lq E. De Giorgi\rq\rq, Universit\`a del Salento, 73100, Lecce, Italy} \\ \footnotesize{$^\text{2}$  School of Mathematics and Statistics, UNSW Sydney, Sydney NSW 2052, Australia}}

\date{\today}

\begin{document}

\maketitle
\begin{abstract}
In recent years, techniques from ergodic theory have been successfully applied to investigate a wide range of real-world phenomena. In this work, we begin to explore how the spectral properties of transfer operators can provide information on the statistical properties of the dynamics of space debris.
We study the motion of an ensemble of debris by a first-return map defined on a spherical section centred on the Earth. The corresponding transfer operator is approximated by a finite-dimensional Markov chain defined on a partition of this sphere. The spectral properties of the corresponding stochastic matrix allow us to detect substructures in the section, such as subsets that are nearly invariant under several iterates of the map (\textit{almost-invariant sets}). This approach, tested here on a simple model of a set of space debris in the Medium-Earth Orbit (MEO) region subject to the Earth's gravitational field and oblateness, can be easily generalised to more complex force fields in order to get relevant information on the dynamics and management of debris (e.g. graveyard orbits).

\end{abstract}



\section{Introduction}  



Space debris is usually defined as human-made non-functioning objects found in space, and in particular orbiting around the Earth. Their number has rapidly increased in the last years: ESA estimates (September 2026) that there are currently over \SI{230}{million} space debris objects from  \SI{1}{mm} to \SI{1}{cm}, \SI{1.5}{million} from  \SI{1}{cm} to \SI{10}{cm} and \SI{68450} greater than \SI{10}{cm}, orbiting Earth \cite{esa2026environment}.    
Many objects are the result of collisions between larger objects; because of this, space debris often represent a serious risk to space flight and are environmental hazards more generally.
Government agencies and private companies have been working for years to address the problem: the European Space Agency is developing ClearSpace-1, a pioneering mission designed to capture and remove an uncooperative piece of debris from Low-Earth Orbit (LEO) \cite{ESAclearspace}. Much research has been dedicated to space debris, both from  theoretical and practical points of view,  to better understand  and predict their dynamics and to address navigation problems such as collision avoidance and space-traffic management  \cite{kessler1978collision,Avanzini2023,Simha2025}.


Traditional approaches in celestial mechanics primarily study the propagation of individual trajectories. Although this perspective is essential for orbit determination and mission analysis, it provides only partial insight into the global organisation of phase space when large ensembles of debris are considered. In fact, other lines of research take a statistical approach in order to address the dynamics of ensembles  (see, for example, \cite{wang2025stochastic, GIUDICI2024}) and also, very recently, apply machine learning techniques, such as clustering methods \cite{Celletti_Vartolomei2025,Celletti_Vartolomei2026}.

In this work, we apply established tools from ergodic theory, more precisely the spectral properties of transfer operators,  to study the evolution of ensembles of debris, in order to capture their statistical properties and to identify \textit{metastable} or equivalently, \lq\lq\textit{almost-invariant}\rq\rq\ regions \cite{Huisinga2006}.
The latter are obtained directly from the leading eigenfunctions of an approximation of the transfer operator; there is a vast literature on the topic (see, for example, the early work \cite{DellnitzJunge99, FROYLAND2005PD} and the more recent technique we use to handle many eigenfunctions \cite{Froyland2019CNSNS}). In the context of celestial mechanics, almost-invariant set computations have been successfully used to describe transport from a quasi-Hilda region near Jupiter \cite{dellnitz2005PRL} and to subdivide resonance regions in the Sun-Jupiter-asteroid three-body problem \cite{dellnitz2005IJBC}. In both cases, a stochastic transition matrix was constructed on a fine grid;  this defined a weighted graph and graph-partitioning techniques were used to find almost-invariant sets. In contrast to \cite{dellnitz2005PRL,dellnitz2005IJBC}, we use a symmetrised transfer operator approximation \cite{FROYLAND2005PD} that yields more accurate almost-invariant sets -- particularly appropriate for the time-reversible dynamics we consider -- and extract multiple sets automatically by constructing sparse eigenbases \cite{Froyland2019CNSNS}.  Our direct use of transfer operator eigenvectors retains dynamic information in the almost-invariant set construction and does not force a partition of the domain.  The detection of almost-invariant sets could be of particular interest in applications, besides its theoretical relevance, for example to choose disposal orbits for decommissioned satellites or other spacecraft (the so-called \textit{graveyard orbits}) \cite{SKOULIDOU2019,Navaz2026}. 


To our knowledge, there are no previous studies addressing the dynamics of space debris with this approach. As a first application of the techniques, we focus on debris situated in the  Medium-Earth Orbit (MEO, between approximately \SI{2000}{km} and \SI{30000}{km})\footnote{Debris are commonly classified according to their altitude into Low-Earth Orbit (LEO, below approximately \SI{2000}{km}), MEO and Geostationary Earth Orbit (GEO,  at distances larger than  \SI{30000}{km} altitude); in each region different forces come into play \cite{vallado2013fundamentals, Celletti_review2017}} where most GPS and communication satellites are positioned. 
In particular, we will consider objects positioned at $\sim$ \SI{3000}{km} from the Earth's surface: at this altitude, the dominant non-Keplerian perturbation of the Earth's gravitational force is given by the Earth's oblateness and in particular by the second-degree zonal harmonic (J2). Higher-order harmonics and non-gravitational perturbations have considerably smaller magnitudes and can be neglected in a first approximation \cite{montenbruck2001book,aerospace_Hu2022}.  This perturbation model is known as the \lq\lq \textit{main problem}\rq\rq\ in the theory of artificial satellites \cite{Brouwer1959,Lara2015,Lara2023}.


We define a Poincaré map for returns of particles to a geocentric sphere of radius $R=9.878137\times 10^3$~km and its associated transfer operator, where the latter is averaged over a large collection of initial velocities. The transfer operator is numerically approximated by counting transitions between a fine grid of boxes on the spherical Poincar\'e surface, yielding a stochastic transition matrix via Ulam's method \cite{ulam1960collection}. 
 
Large eigenvalues of this transition matrix correspond to slow mixing for the associated Markov chain, which approximates ensembles of the true deterministic orbital dynamics on the Poincar\'e surface. 
The corresponding eigenvectors encode 
many almost-invariant sets on the Poincar\'e surface \cite{FROYLAND2005PD}, and the individual almost-invariant sets can be isolated using the SEBA algorithm  \cite{Froyland2019CNSNS}.

The paper is organised as follows.
In Section \ref{Sec: model}, we define the equations of motion. The setup of initial conditions is outlined in Section \ref{sec:initial_velocity_kepler}. The Poincar\'e map and the Perron–Frobenius operator are defined in Section \ref{Poincare-section}.  Section \ref{sec:TOappox_Ulam} addresses the finite-dimensional discretisation of the transfer operator by the Ulam method defined on a sphere. In order to implement it, a partition of the sphere is needed, obtained by the HEALPix tessellation scheme  detailed in Section \ref{Healpix-grid}. In Section \ref{sec:almost_invariants_sets} we define almost-invariant sets and apply the SEBA algorithm to the eigenvectors of the symmetrised approximated transfer operator.  In Section \ref{sec:numerics} we perform numerical computations in two cases and discuss how to identify \lq\lq optimal\rq\rq\ almost-invariant sets.
The final section concludes with future perspectives.


\section{Model}   \label{Sec: model}

\subsection{Earth Gravitational Potential and Equations of Motion}\label{sec:equations}
Consider two point masses, $M$ and $m$, separated by a distance $r$.  They interact through a mutual attractive force, known as Newton's gravitational force, given by
\begin{equation*}
        \bm{F} = -\,\mathcal{G}\,\frac{m M}{r^{2}}\,\hat{\bm{r}},
\end{equation*}
where $\mathcal{G}$ is the universal gravitational constant and $\hat{\bm{r}}$ is the unit vector pointing from one mass to the other.  Positions and velocity vectors will be represented by bold characters, while the corresponding standard ones refer to their norms. The potential can be expressed as 
\begin{equation}\label{gravitational_potential_2mM}
    U(r) = \,\mathcal{G}\,\frac{m M}{r}.
\end{equation}
Since in this work we take into account only gravitational forces,  a piece of space debris (and in general of satellites)  can be approximated with a point mass particle; the second body, i.e. the Earth,  has a mass \(M_\text{E}\) many orders of magnitude larger than the mass of the debris. Additionally, due to the Earth's rotation, the Earth is not a perfect sphere but it is slightly flattened at the poles and bulges at the equator. The equatorial bulge exerts a small but measurable force on satellites, pulling them toward the equatorial plane. As a result, the satellite's orbital plane experiences precession. Although this effect is much weaker than the gravitational attraction of the Earth's barycentre, it still causes noticeable perturbations, especially for low-altitude bodies, which are the primary focus of this work. We account for the Earth's oblateness by modelling it as an ellipsoid with the axis of symmetry perpendicular to the equatorial plane and passing through its centre.

Thus, the gravitational potential given in \eqref{gravitational_potential_2mM} acting on a body in $\bm r$ whose distance from the centre of the Earth is $r>R_\text{E}$ ($R_\text{E}$  Earth's equatorial radius) can be generalised  by summing up the contributions of each individual mass element $dm=\rho(\bm{s})\ d^3\bm{s}$ as
\begin{equation}\label{gravitational_potential_Earth}
 U(\bm{r})= m_\text{S}\,\mathcal{G}\,\int_{V_\text{E}}\frac{\rho(\bm{s})}{\|\bm{r}-\bm{s}\|}\ d^3\bm{s}  
\end{equation}
where  $\rho(\bm{s})$ is the density at some point $\bm{s}$, $m_\text{s}$  the satellite's mass,  $\|\bm{r}-\bm{s}\|$  the satellite's distance from  $\bm{s}$ and $V_\text{E}$ is the Earth volume. 

 The term $1/\|\bm{r}-\bm{s}\|$ in \eqref{gravitational_potential_Earth} can be expanded in a series for $s/r$. 
 In this work we will take into account only terms up to the second order which can be calculated easily and depend only on the distance \( r \) and the latitude of the space debris (see the computation in Appendix \ref{appendix:U-derivation})\footnote{The computation of higher order terms can be found in textbooks such as  \cite{Kaula1966, montenbruck2001book}}.

We consider a quasi-inertial geocentric frame  $Oxyz$, with origin $O$ at the centre of the equatorial plane (coinciding with the $xy$ plane)\footnote{This frame is sometimes called \textit{Geocentric Equatorial Coordinate System}, see \cite{vallado2013fundamentals,beutler2005methods} for further details on this system.}: in this system $\bm{r} = (x, y, z)$, where $z$ is the Earth's axis of symmetry and rotation.   

The potential $U$ can be written as:
\begin{equation}\label{gravity_potential_cartesian_coordinates}
U(r,z)
= \frac{m_\text{S}\mu_\text{E}}{r}
\left[
1 -  \frac{J_2}{2}
\left(\frac{R_\text{E}}{r}\right)^2
\left(3\left(\frac{z}{r}\right)^2-1\right)
\right]
\end{equation}
 where $\mu_\text{E} = \mathcal{G}M_\text{E}$ denotes the Earth's gravitational parameter and the constant $J_2$ is defined in \eqref{J2}. Table \ref{constants_eqs_motion} summarises the numerical values of the constants.

In this frame, we define polar coordinates, with $z$ as polar axis:  $(\theta,\phi)$ are,  respectively, colatitude and longitude, with $\theta\in (0,\pi)$ and $\phi\in[0,2\pi)$. Hence the vector $\bm{r}$ in Cartesian coordinates is $\bm{r}=r(\sin\theta\cos\phi,\sin\theta\sin\phi,\cos\theta)$.

Considering only Earth's gravity as above, the motion of the space debris in Cartesian coordinates is given by 
\begin{equation}\label{motion_cartesian_coordinates}
m_\text{S}\ddot{x} = \frac{\partial U(r,z)}{\partial x}, \qquad
m_\text{S}\ddot{y} = \frac{\partial U(r,z)}{\partial y}, \qquad
m_\text{S}\ddot{z} = \frac{\partial U(r,z)}{\partial z},
\end{equation}
and therefore with the potential given in \eqref{gravity_potential_cartesian_coordinates}, we obtain 
\begin{align}
\ddot{x}&=-\frac{\mu_\text{E}x}{r^3} + \frac{\mu_\text{E}R_\text{E}^2}{r^5} \left[J_2 \left(\frac{15}{2}\frac{xz^2}{r^2}-\frac{3}{2}x\right)\right], \label{motion_eq_x} \\
\ddot{y}&=-\frac{\mu_\text{E}y}{r^3} +\frac{\mu_\text{E}R_\text{E}^2}{r^5}\left[J_2\left(\frac{15}{2}\frac{yz^2}{r^2}-\frac{3}{2}y\right)\right], \label{motion_eq_y} \\
\ddot{z}&=-\frac{\mu_\text{E}z}{r^3} + \frac{\mu_\text{E}R_\text{E}^2}{r^5}\left[ J_2 \left(\frac{15}{2}\frac{z^3}{r^2}-\frac{9}{2}z\right)\right]. \label{motion_eq_z}
\end{align}
These are the standard equations of motion that account only for the Earth's oblateness and are a perturbation of the Keplerian case. 
In this case, energy and the $z$-component of the angular momentum are conserved during the motion.

\begin{table}
 \begin{center}
\begin{tabular}{| c | l | c | c |}
\hline  
Symbol & Description & Value  & Units  \\ \hline
\hline 
$\mu_\text{E}$ & Earth's gravitational parameter &  \num{398600.4415e9} &  ~\si{m^3/s^2} \\ 
\hline 
$R_\text{E}$ & Equatorial radius of the Earth & \num{6378.137e3} & ~\si{m}  \\  \hline
$J_2$  & Second zonal harmonic coefficient & \num{1082.63e-6} & -  \\
\hline
\end{tabular}
\end{center}
\caption{Rounded values reported in \cite{montenbruck2001book}.}
\label{constants_eqs_motion}
\end{table}

\subsection{Initial velocities  for the Keplerian case}\label{sec:initial_velocity_kepler}

For the Keplerian motion (i.e.  neglecting the $J_2$ effect),  the orbital energy $E$ per unit of mass for the orbiting particle, which is preserved during the motion, can be written as
\begin{equation}\label{Keplerian_energy}
E = \frac{1}{2}v^2 - \frac{\mu_\text{E}}{r},
\end{equation}
where $v$ is the speed of the satellite. Given an initial position vector  $\bm{r}_0$, we determine an initial velocity $\bm{v}_0$ perpendicular to $\bm{r}_0$, so that the length of angular momentum \(h=\|\bm{r}_0\times \bm{v}_0\|\) (constant along the motion), is simply given by \(h=r_0v_0\). By straightforward considerations, the orbital parameter \(e\) (\textit{eccentricity}, which coincides with the eccentricity of the ellipse $e=\sqrt{1-b^2/a^2}$ where $a,b$ denote the semimajor and the semiminor axis, respectively) can be related to the specific angular momentum $h$ and the specific energy $E$ by
\begin{equation*}
e = \sqrt{1 + \frac{2 h^2 E}{\mu_\text{E}^2}}.
\end{equation*}

By inverting this relation and substituting the energy $E$ given in \eqref{Keplerian_energy}, one can solve for the possible values of the initial speed $v_0$ at a given distance $r_0$ and eccentricity $e$. In this work, we consider elliptical orbits, which occur when \(0 \leq e < 1\) (equivalently, when \(E < 0\)). The case \(e=0\) represents circular orbits. This yields two possible values for $v_0$:
\begin{equation}
v_{0} = \sqrt{\frac{(1 + e)\,\mu_\text{E}}{r_0}}, \label{initial_speed} \qquad 
v_{0} =\sqrt{\frac{(1 - e)\,\mu_\text{E}}{r_0}}. 
\end{equation}
The first solutions correspond to the motion starting at the \textit{pericenter} of the elliptical orbit, where the position is at the minimum radius $r_- = a(1 - e)$ and the velocity is maximum. The latter solution represent the motion starting at the \textit{apocenter}, where the position is, instead, at the maximum radius $r_+ = a(1 + e)$ and its velocity is minimum. The derivations provided above are standard formulas commonly found in many textbooks. For example, you can refer to \cite{Murray_Dermott_2000,montenbruck2001book,Celletti2010, Celletti2025} for further details. 

{Since the potential with the $J_2$ term we consider is a small perturbation of the Keplerian case, in a heuristic approach, we will choose initial velocities 
varying by 1\% from $v_0$ obtained from \eqref{initial_speed}. In particular, we set the initial velocities varying in a small range $[V_-,V_+]$, where $V_-=0.99v_0$ and $V_+=1.01v_0$.} 
 
\subsection{Dynamics on a Poincar\'e section \texorpdfstring{\(\mathcal{S}\)}{S}}\label{Poincare-section}

We may consider the system of second-order differential equations \eqref{motion_eq_x}--\eqref{motion_eq_z} as a first-order system evolving on position-velocity space in $\mathbb{R}^3\times\mathbb{R}^3$.
The evolution of this first-order system defines a flow map $\varphi:\mathbb{R}\times\mathbb{R}^3\times\mathbb{R}^3\to\mathbb{R}^3\times\mathbb{R}^3$, where $\varphi(t,\bm r_s,\bm v_s)=(\bm r_{s+t}, \bm v_{s+t})$ for all $t\in\mathbb{R}$, and the trajectory $\{(\bm r_t,\bm v_t)\}_{t\in\mathbb{R}}$ satisfies \eqref{motion_eq_x}--\eqref{motion_eq_z}.
Let $$\mathcal{S}=\{\bm r:\|\bm r\|=R\}\subset \mathbb{R}^3$$
denote the $2$-sphere of radius $R>R_E$ ($R=9.878137\times 10^3$~km) , 
representing a spherical shell enveloping the Earth, and $\Pi_{\mathcal{S}}:\mathcal{S}\times\mathbb{R}^3\to \mathcal{S}$ denote the canonical projection of sphere-velocity space onto positions on $\mathcal{S}$, i.e.\ $\Pi_{\mathcal{S}}(\bm r, \bm v)=\bm r$.
Similarly, let $\Pi_{\bm{v}}:\mathcal{S}\times\mathbb{R}^3\to \mathbb{R}^3$ denote the canonical projection onto velocities in $\mathbb{R}^3$, i.e.\ $\Pi_{\bm{v}}(\bm r,\bm v)=\bm{v}$.
\subsubsection{Trajectory evolution on the Poincar\'e section \texorpdfstring{$\mathcal{S}$}{S}}
We define a Poincar\'e map $T:\mathcal{S}\times\mathbb{R}^3\to \mathcal{S}\times\mathbb{R}^3$ by $$T(\bm r,\bm v)=\varphi(\tau(\bm r, \bm v),\bm r, \bm v),$$ 
where,
\begin{equation*}
    \label{eq:tau}
\tau(\bm r, \bm v)=\inf\{t>0:\|\Pi_{\mathcal{S}}\circ \varphi(t,\bm r, \bm v)\|=R\mbox{ and } (\Pi_{\mathcal{S}}\circ \varphi(t,\bm r, \bm v))\cdot (\Pi_{\bm v}\circ \varphi(t, \bm{r}, \bm v))<0\}
\end{equation*}
records the first time the trajectory starting at $(\bm r, \bm v)$ enters\footnote{By \textit{enters} we mean the trajectory progresses from a position vector $\bm r$ with a radius larger than $R$ to a position vector with radius smaller than $R$.} $\mathcal{S}$.
We are interested in the statistics of the discrete trajectories on $\mathcal{S}$ formed by repeated entry piercings of the spherical shell $\mathcal{S}$, namely the  Poincar\'e orbits $\{\Pi_{\mathcal{S}}\circ T^n(\bm r, \bm v)\}_{n\ge 0}\subset \mathcal{S}$ for various initialisations $(\bm r, \bm v)\in \mathcal{S}\times \mathbb{R}^3$.


\subsubsection{Density evolution on the Poincar\'e section \texorpdfstring{$\mathcal{S}$}{S}}
\label{sec:PF}
To facilitate this, we introduce the Perron--Frobenius operator $\mathcal{P}:L^1(\mathcal{S}\times \mathbb{R}^3)\to L^1(\mathcal{S}\times \mathbb{R}^3)$ for $T$ defined by 
\begin{equation*}\label{PF}   
\mathcal{P}F=F\circ T^{-1}\cdot |\det D(T^{-1})|.\end{equation*}
To create interesting orbits to study the average statistics of trajectories on $\mathcal{S}$, we initialise trajectories tangential to a smaller sphere $\mathcal{S}_0=\{\bm r:\|\bm r\|=R_0\}\subset \mathbb{R}^3$ with $R_E<R_0<R$.
The initial velocities lie in the tangent space of a  $T_{\bm r}\mathcal{S}_0$ for $\bm{r}\in \mathcal{S}_0$ and have speeds in a narrow range. 
More precisely, define the set $$\mathrm{Vel}_{\bm r}=\{\bm v: \bm v\in T_{\bm r}\mathcal{S}_0\subset\mathbb{R}^3, V_-\le\|\bm{v}\|\le V_+\},$$ where $0<V_-\lesssim V_+$ are constants specifying the range 
of the initial speeds of trajectories.
In our first experiment in Section \ref{sec:uniform}, we initialise trajectories with a uniform distribution on the bundle $\mathcal{B}_0=\bigcup_{\bm r\in \mathcal{S}_0}\left(\{\bm r\}\times \mathrm{Vel}_{\bm r}\right)$, that is, with density function $F_0(\bm r,\bm{v})=C\cdot\mathbf{1}_{\mathcal{S}_0}(\bm r)\cdot \mathbf{1}_{\mathrm{Vel}_{\bm r}}(\bm{v})$, where $C$ is a constant\footnote{From here on, whenever we say ``density'' or ``distribution'' we mean a normalised object and omit the scaling constant.} chosen so that $\int_{\mathcal{S}_0\times\mathbb{R}^3} F_0(\bm{r},\bm{v})\ d\bm{r}\ d\bm{v}=1$.
Denote by $T_0:\mathcal{S}_0\times \mathbb{R}^3\to \mathcal{S}\times \mathbb{R}^3$ the Poincar\'e-like map that evolves an initial condition on $\mathcal{B}_0$ to $\mathcal{S}\times\mathbb{R}^3$. 
The map $T_0$ is defined analogously to $T$ and will record the position and velocity of the initial inward piercing of $\mathcal{S}$ (after first passing outward through $\mathcal{S}$ because $\mathcal{S}_0$ has a smaller radius).
An initial single application of the Perron--Frobenius operator $\mathcal{P}_0:L^1(\mathcal{S}_0\times \mathbb{R}^3)\to L^1(\mathcal{S}\times \mathbb{R}^3)$ corresponding to $T_0$ brings the initial density $F_0$ on $\mathcal{B}_0$ to an initial density $F$ on $\mathcal{S}\times\mathbb{R}^3$. 

Further repeated iteration $\mathcal{P}^n F$, $n=1,2,\ldots$ evolves this initial  distribution $F$ 
forward for $n$ iterates of the Poincar\'e map $T$.
At a specified iteration time $n^*$, we will discard the velocity information and record only the distribution on $\mathcal{S}$.
Later we will discretise the operator $\Pi_{\mathcal{S}}\circ\mathcal{P}^{n^*}$ and compute statistics on $\mathcal{S}$ corresponding to repeated iteration of this projected operator.
Repeated iteration of $\Pi_{\mathcal{S}}\circ\mathcal{P}^{n^*}$ assumes that at each iteration the future evolution for the next iteration is initialised with a distribution $\tilde{F}$ on $\mathcal{S}\times \mathbb{R}^3$, where 
$\int_{\Pi_{\bm v}^{-1}(\bm{v})} \tilde{F}(\bm r,\bm v)\ d\bm{r}=\int_{\Pi_{\bm v} ^{-1}(\bm{v})} F(\bm r,\bm v)\ d\bm{r}$
on $\mathcal{S}$;  that is, the spatial distribution $\int_{\Pi_{{\mathcal{S}}}^{-1}(\bm r)} F(\bm r,\bm v)\ d\bm{v}$ is evolved to $\int_{\Pi_{{\mathcal{S}}}^{-1}(\bm r)} \tilde{F}(\bm r,\bm v)\ d\bm{v}$, but the velocity distribution of $\tilde{F}$ is unchanged from the velocity distribution of $F$ in the sense given above.

\section{Transfer operator approximation via HEALPix discretisation}\label{sec:TOappox_Ulam}
To create a numerical estimate of $\Pi_{\mathcal S}\circ \mathcal{P}^{n^*}$ we need to discretise the spherical section $\mathcal{S}$ into small-diameter grid elements. The HEALPix (acronym for Hierarchical Equal Area isoLatitude Pixelization) pixelisation system \cite{Górski_2005} for a sphere has several features that make it well-suited to our objectives. We briefly introduce some features below, but for further technical details, please refer to \cite{Górski_2005} or, for complete software documentation and resources, visit \href{https://healpix.sourceforge.io}{https://healpix.sourceforge.io}.

\subsection{Description of the HEALPix grid}\label{Healpix-grid}

  The sphere $\mathcal S$ is tessellated into a hierarchical tessellation  $\mathfrak{S}_N=\{S_1,\ldots,S_N\}$ composed of curvilinear quadrilaterals $S_i$, $i=1,\ldots,N$ such that $\mathcal S=\bigcup_{i=1}^N S_i$. At any given resolution, each partition element $S_i$ has identical area.  

The base pixelisation divides the 2-sphere into \num{12}  partition elements $S_1,\ldots, S_{12}$, where \num{4} of them are located at the \textit{north polar cap},  \num{4} at the \textit{equatorial belt} and \num{4} at the \textit{south polar cap}, respectively.
\begin{figure}
    \centering
\includegraphics[scale=0.22]{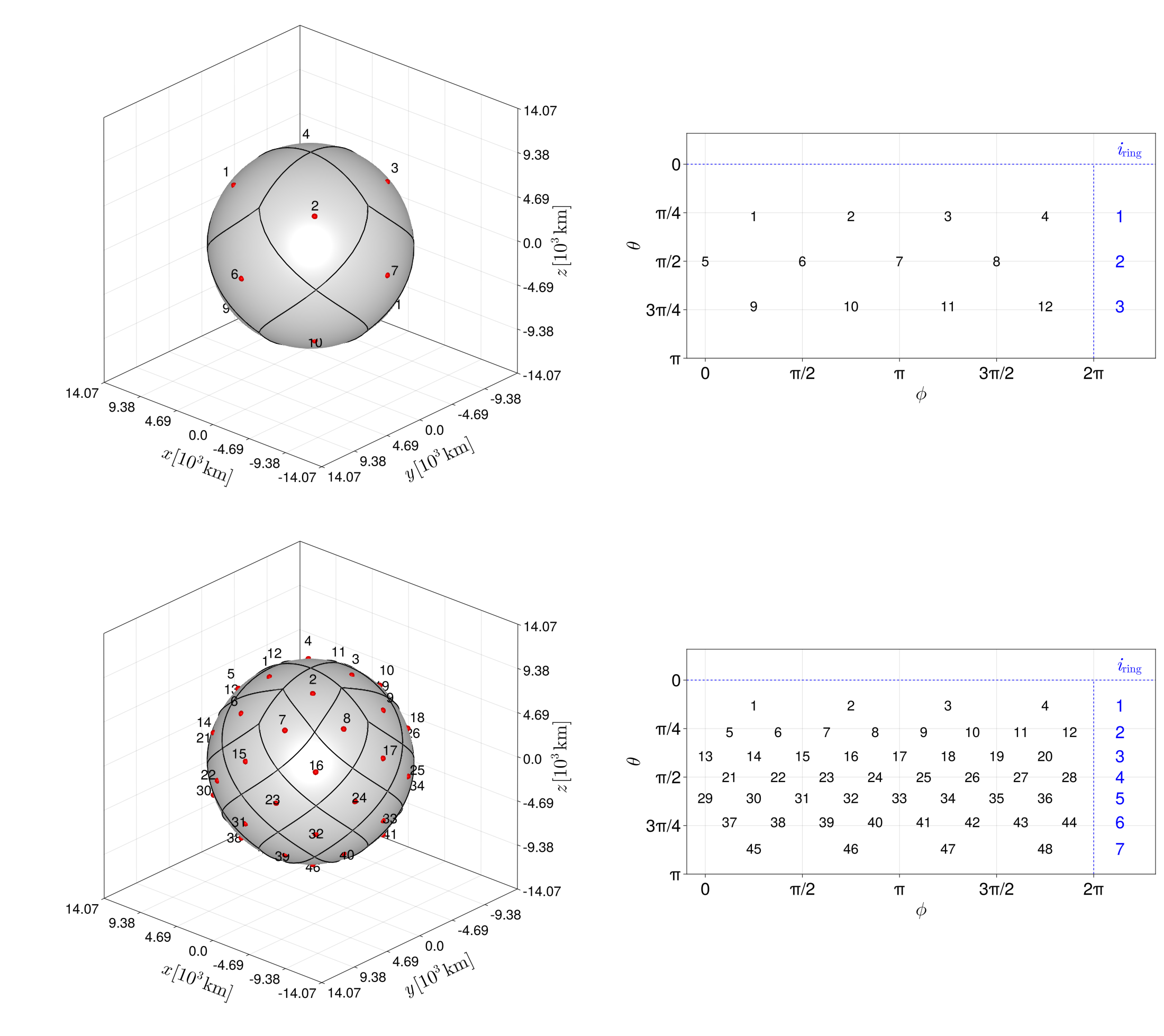}
    \caption{Illustration of the HEALPix ring scheme index for \(\rho = 1\) (top) and \(\rho = 2\) (bottom) {on the Poincaré section $\mathcal{S}$}.}
    \label{fig:healpix_figure}
\end{figure}
Each of these \num{12}  grid cells can be further subdivided into four sub-partition elements. This process can be repeated many times, allowing the size of a partition element to be reduced to an arbitrarily small diameter, and enabling a hierarchical structure suitable for refining numerical procedures and investigating their convergence. The resolution of the grid of the base-resolution is expressed by the parameter $\rho$, which defines the number of divisions along its side. Thus, a HEALPix map has  $N=\num{12}{\rho}^2$  partition elements of the same area, which can be ordered according to either a 
\textit{ring} or \textit{nested} scheme.  In what follows, we consistently use the former scheme, which counts the partition elements as they move from the north pole to the south pole along each ring.

Furthermore, once a reference frame is established (see Sec. \ref{sec:equations}), HEALPix can assign an index to a specific point in the space based on its corresponding grid cell within a HEALPix sphere. The index is determined solely by the direction of the position vector, not by its length.
HEALPix also defines a representative point $c_i$, referred to as the centre for each element $S_i$. These points, which are defined analytically (see formulas in Sec. 4.1 of \cite{Górski_2005}), lie on iso-latitude rings and are uniformly spaced in longitude along each ring. At each $S_i$, they represent midpoints on the same parallels as its two middle vertices.

For a resolution parameter \(\rho\), the grid cells are arranged on  \(4 \rho - 1\) rings (and we denote the ring index by $i_\textit{ring}$, with $i_\textit{ring}=1,\ldots,4\rho-1$). Fig. \ref{fig:healpix_figure} illustrates the tessellation of the sphere $\mathcal{S}$ (left side) and the distribution of the centres $c_i$ (red points) of each element $S_i$ for two low-resolution cases: \(\rho = 1\) (top) and \(\rho = 2\) (bottom). The centres $c_i$ are ordered according to a ring scheme (with the index $i=1,\ldots,N$). A clearer illustration of this scheme, in terms of $\theta,\phi$, is  also shown in the table on the right side of the figure \ref{fig:healpix_figure}, whereas the ring number $i_\text{ring}$ is also illustrated on the right side.

Our numerical procedure employs the Julia package  \verb"Healpix.jl"  \cite{2021ascl.soft09028T} v4.2.4 which automatically creates the HEALPix partition of cardinality $N=12\rho^2$ at a given resolution $\rho$, with the ring-indexing scheme.
There are many helper functions, for example, given a vector expressed in Cartesian coordinates (resp.\ spherical angular coordinates) \verb"vec2pixRing" (resp.\ \verb"ang2pixRing") returns the unique ring index $i$ of the partition element $S_i$ that the vector passes through.
For a given index in the ring-indexing scheme, inverse functions such as \verb"pix2vecRing" and \verb"pix2angRing" return Cartesian coordinates and  spherical angular coordinates, respectively\footnote{Note that element indexes of $S_i$ in \cite{Górski_2005} are 0-based, i.e. $i\in\{0,\ldots, N-1\}$,
while we follow the 1-based ring scheme implemented in Julia,  i.e. $i\in\{1,\ldots, N\}$.}.

\subsection{Approximation of \texorpdfstring{$\Pi_S\circ\mathcal{P}^{n^*}$}{P} with Ulam's method}\label{sec:Ulam}
\begin{center}
\begin{figure}
    \centering
    \includegraphics[scale=0.11]{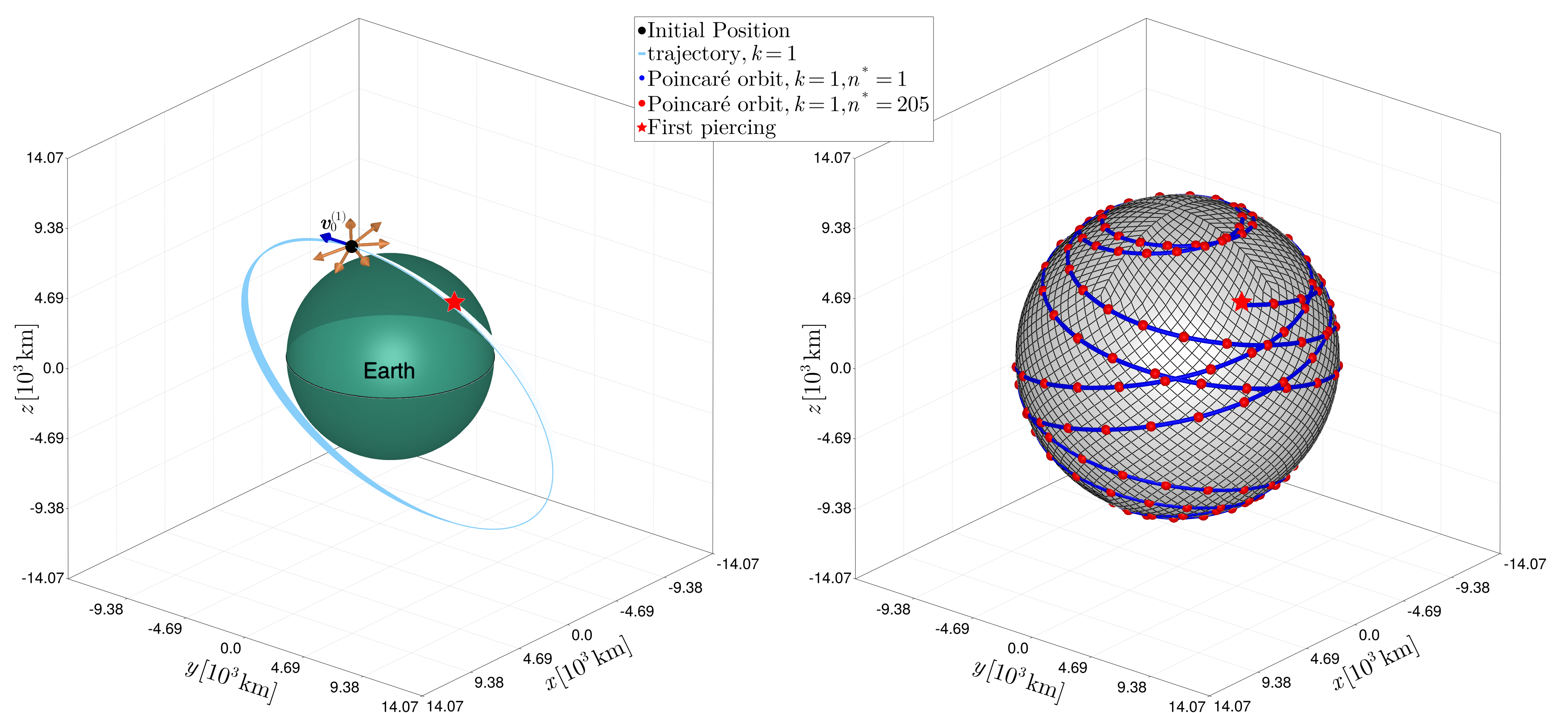}
    \caption{\textit{Left:} the arrows are 7 initial velocities; the trajectory with initial velocity \(\bm{v}_0^{(1)}\) (see \eqref{initial_velocities}) is plotted over a time period $[0, \SI{5.0e5}{s}]$. \textit{Right:}  the corresponding Poincaré orbit on the section \( \mathcal{S} \)  partitioned by a HEALPix sphere with a resolution \( \rho = 16 \), integrated over 16 (Julian) years. The red dots are plotted every $n^*=205$ returns to $\mathcal{S}$.}
   \label{fig:healpix_ic_AC}
\end{figure}
\end{center}

We will use the HEALPix grid of the spherical section \(\mathcal{S}\) introduced in Sec. \ref{Healpix-grid}  to estimate the finite-dimensional approximation of the Perron-Frobenius operator $\Pi_S\circ\mathcal{P}^{n^*}$. To this end, we consider $n^*$ iterates of the Poincar\'e map $T:\mathcal{S}\times\mathbb{R}^3\to \mathcal{S}\times\mathbb{R}^3$, followed by projection onto the position coordinate using $\Pi_{\mathcal{S}}:\mathcal{S}\times\mathbb{R}^3\to\mathcal{S}$.
To construct the Ulam estimate of $\Pi_S\circ\mathcal{P}^{n^*}$ we first construct a discrete set $\mathcal{D}_{J,K}$ of sample points on $\mathcal{S}\times\mathbb{R}^3$ as follows.
\begin{enumerate}
    \item Choose a HEALPix resolution $\rho'\le \rho$, which contains $12(\rho')^2$ partition elements, and either:
    \begin{enumerate}
        \item Construct $\{\bm r_0^{(j)}\}_{j=1}^{J}\subset \mathcal{S}_0$ as centres of the HEALPix partition elements on $\mathcal{S}_0$, where $J=12(\rho')^2$.
\item Choose a single $\bm r_0\in \mathcal{S}_0$ as described at the beginning of Section \ref{sec:explosion}.
In this case $J=1$.
    \end{enumerate}
    \item For each $j=1,\ldots,J$, we  uniformly sample velocities $\bm v^{(j,k)}_0\in T_{\bm r_0^{(j)}}\mathcal{S}_0$ for $k=1,\ldots,K$. 
    {In case 1(b) above, this choice simulates a ``two-dimensional tangential explosion'' at a single location $\bm r_0\in \mathcal{S}_0$.} In our case $r_0=R_0$ defined above.
    Using Keplerian dynamics as a guide, we fix an initial eccentricity $e = e_0$ and find the magnitude of the initial velocity  using \eqref{initial_speed}:
    $v_{0} =\sqrt{\frac{(1 + e)\,\mu_\text{E}}{r_0}}$.
    We then randomly define \( K \) values $v_0^{(k)}$ such that {$v_0^{(k)}\in[V_-,V_+]$},    
    and finally define \( K \) initial velocities uniformly equispaced  in the tangent plane \( T_{\bm{r}_0} \mathcal{S}_0 \): 
    \begin{equation}\label{initial_velocities}
    \bm{v}_0^{(k)}=v_0^{(k)}\left(\cos\left[2\pi (k-1)/K\right] \bm{e}_1+\sin\left[2\pi (k-1)/K\right] \bm{e}_2\right) ,\,  k = 1, \ldots, K,
\end{equation}
where
     $\bm{e}_1=\frac{\bm{r}_0\times \hat{\bm{z}}}{\|\bm{r}_0\times \hat{\bm{z}}\|}$ and  $\bm{e}_2=\frac{\bm{e}_1\times \bm{r}_0}{\|\bm{e}_1\times \bm{r}_0\|}$
    (\lq\lq$\times$\rq\rq\ denotes the vector product, \(\hat{\bm{z}}\) is the unit vector along the {positive} $z$ axis).
\begin{figure}
    \centering
\includegraphics[scale=0.12]{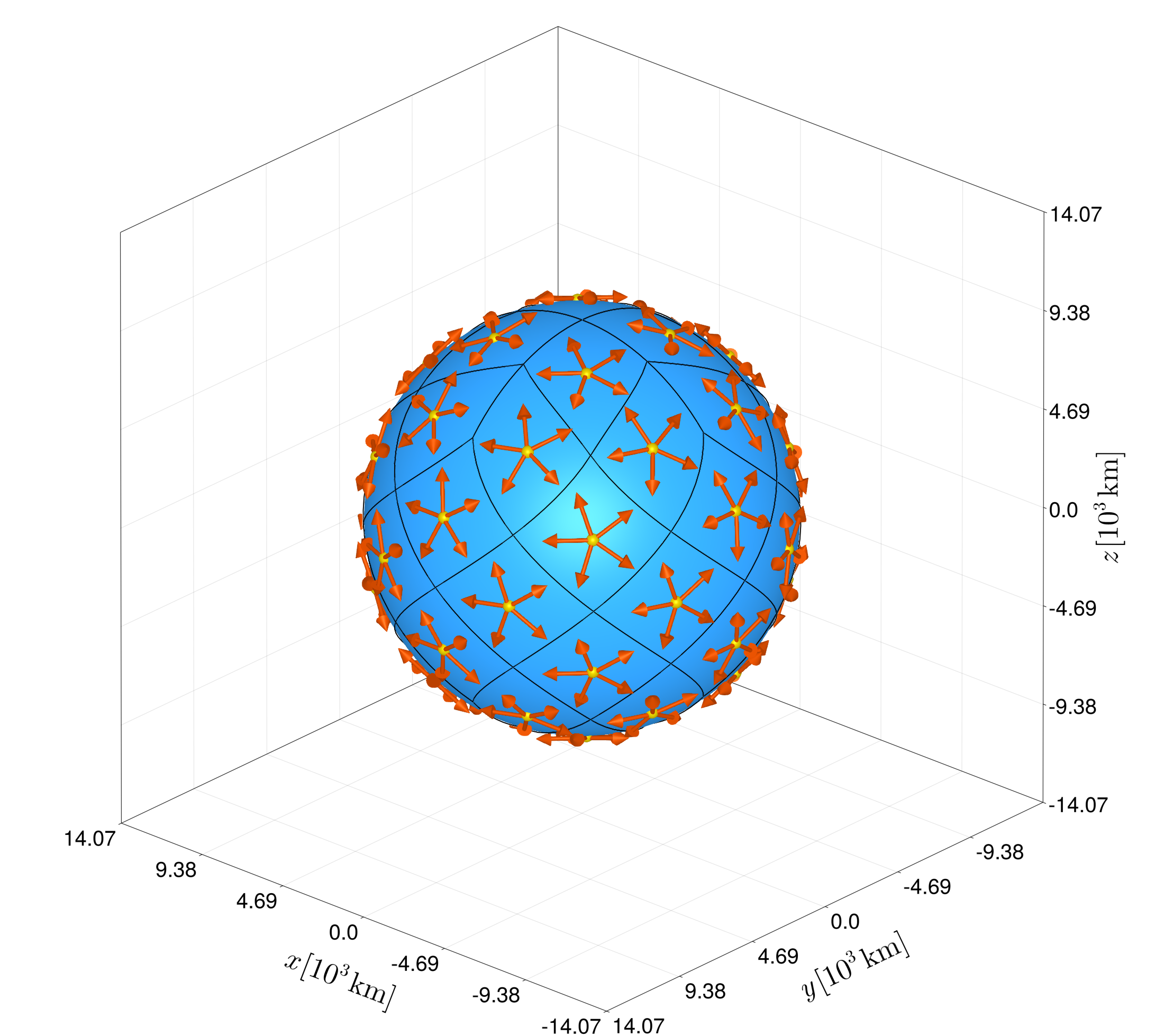}
    \caption{Illustration of the uniform sampling for \(\rho' = 2\) and $K=5$ on the section $\mathcal{S}_0$. No scale is implied for the velocities.}
    \label{fig:uniform_sampling_S0}
\end{figure}
    \item Finally we evolve the $JK$ initial conditions $(\bm r_0^{(j)},\bm v_0^{(j,k)}), 1\le j\le J, 1\le k\le K$ from $\mathcal{S}_0$ to $\mathcal{S}$ using the Poincar\'e-like map $T_0$, i.e.\ $(\bm r^{(j)}, \bm v^{(j,k)})=T_0(\bm r_0^{(j)},\bm v_0^{(j,k)})$.  This yields the discrete collection of $JK$ points $\mathcal{D}_{J,K}:=\{(\bm r^{(j)}, \bm v^{(j,k)})\}, 1\le j\le J,\ 1\le k\le K$ on $\mathcal{S}\times\mathbb{R}^3$.
\end{enumerate}
We construct our estimate of $\Pi_{\mathcal S}\circ\mathcal{P}^{n^*}$ by estimating the likelihood of transitions under $T^{n^*}$ between all pairs of partition cell $S_i, S_j$ as below. 
\begin{equation}
\label{ulameqn}
P_{ij}=\frac{\#\{\Pi_{\mathcal{S}}(\mathcal{D}_{J,K})\in S_i, \Pi_{\mathcal{S}}(T^{n^*}(\mathcal{D}_{J,K}))\in S_j\}}{\#\{\Pi_{\mathcal{S}}(\mathcal{D}_{J,K})\in S_i\}}.
\end{equation}
These transitions will depend to a certain extent on the particular initialisation on $\mathcal{S}_0$.
Figures \ref{fig:healpix_figure}--\ref{fig:healpix_ic_AC} illustrate various aspects of the above procedure.  

\section{Numerical identification of almost-invariant sets}\label{sec:almost_invariants_sets}

We are looking for global dynamic substructures in the Poincar\'e section $\mathcal S$, and in particular, subsets of the section that are close to invariant under several iterates of the lifted and projected Poincar\'e map, namely $\Pi_{\mathcal{S}}\circ T^{n}\circ \Pi_\mathcal S^{-1}$.
In the language of dynamical systems, these are \emph{almost-invariant sets} \cite{DellnitzJunge99}.
\begin{figure}
     \centering
     \includegraphics[scale=0.2]{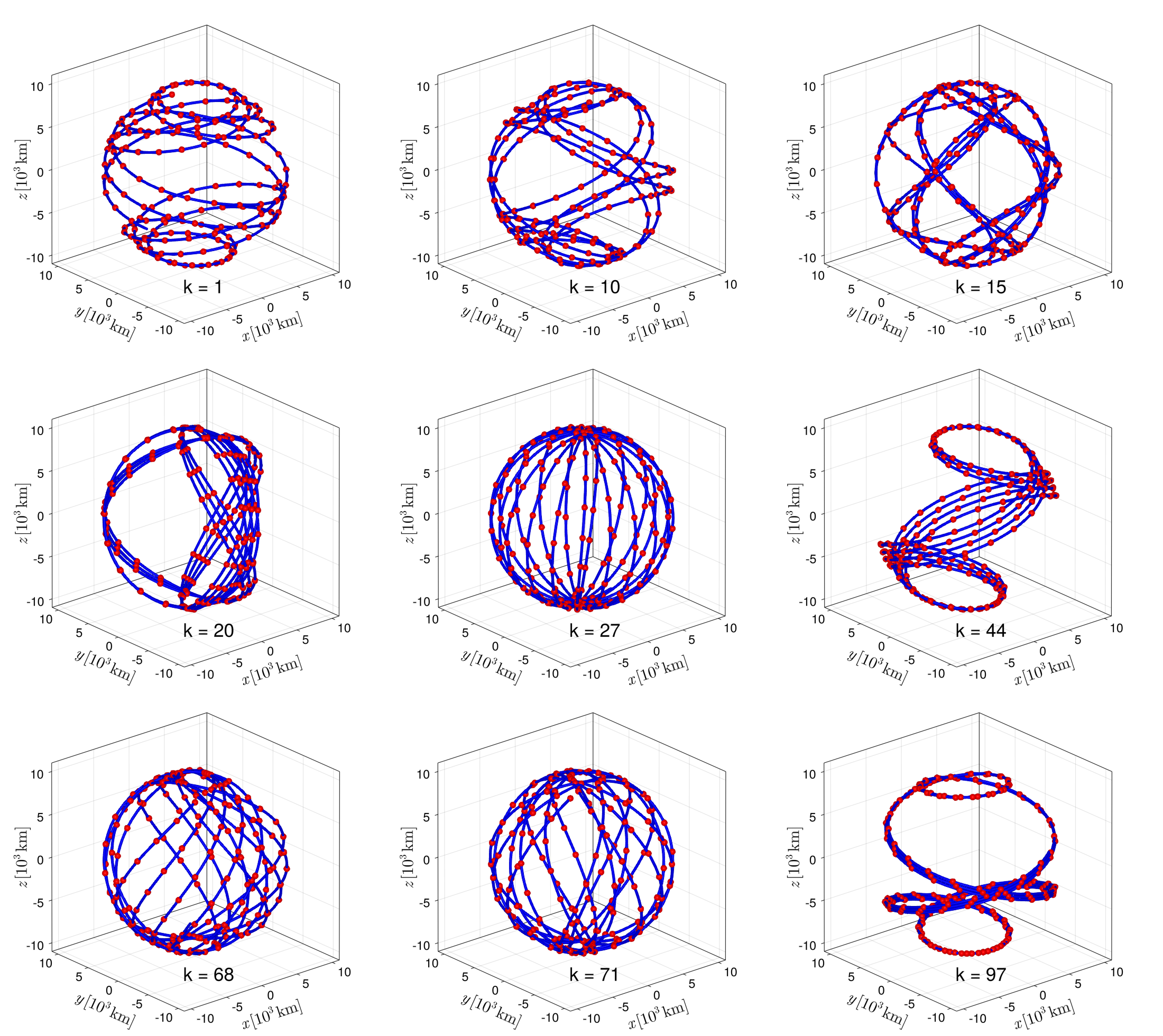}
     \caption{Orbits of the projection of the Poincar\'{e}-map $T$ on $\mathcal{S}$ are shown in blue, starting at the initial position $\bm{r}_0$ as described in option 1 (Arctic Circle) at the start of section \ref{sec:explosion}. In each panel, the initial velocity $\bm{v}_0^{(k)}$ is given by  \eqref{initial_velocities}, according to the value of $k$ indicated. Here, initial velocities are $v_0 \sim \SI{7141.69}{m/s}$.  
     Each Poincar\'{e} map orbit shown represents $\SI{39916}{}$ crossings of the section $\mathcal{S}$. The red dots (representing a sample of the blue orbit) show the Poincar\'{e} orbit every 205 steps, as used for the construction of the transition matrix $P$ in \eqref{ulameqn}.} 
     \label{fig:Poincaré:maps-AC}
 \end{figure}
\begin{figure}
     \centering
     \includegraphics[scale=0.2]{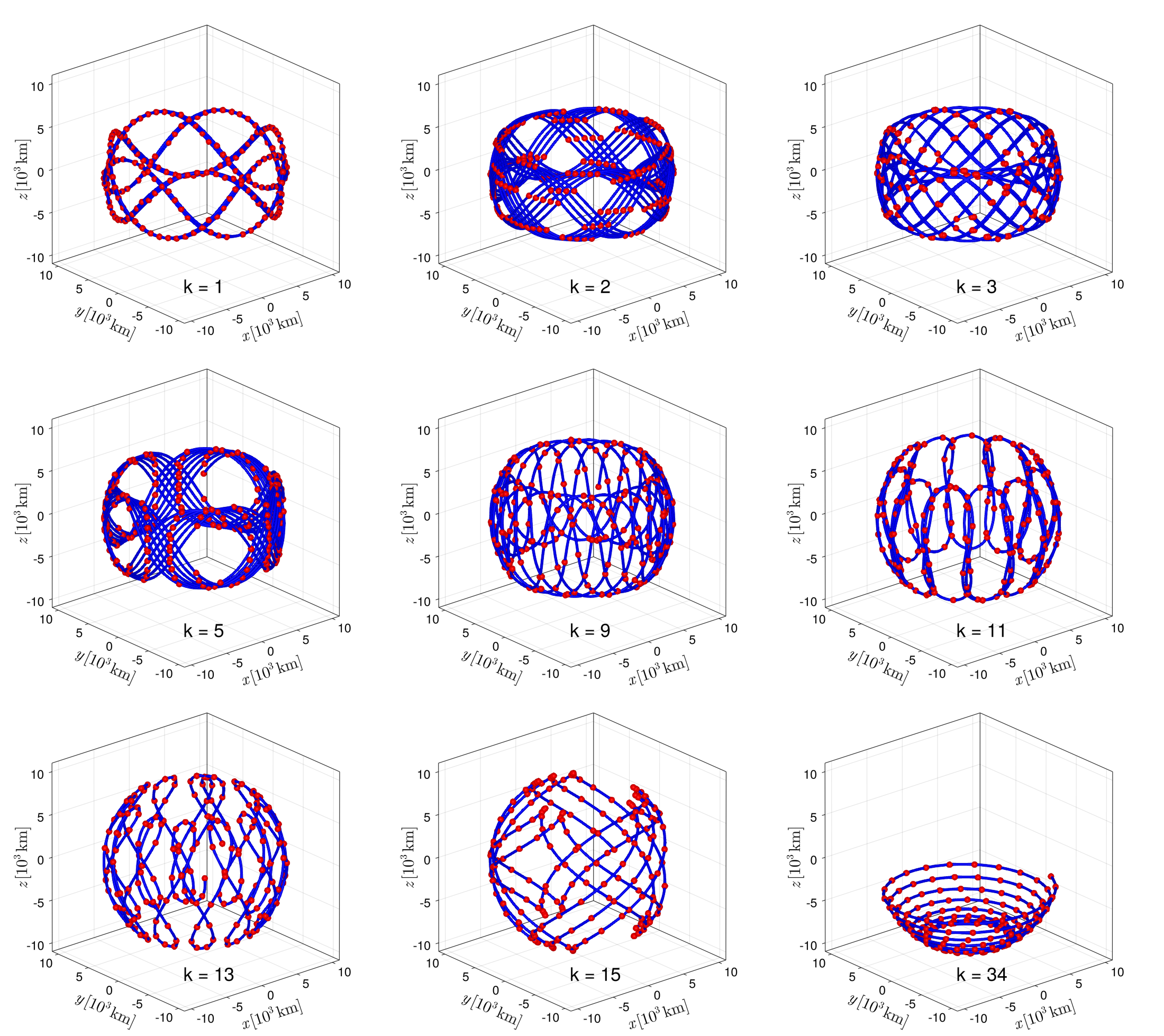}
     \caption{Orbits of the projection of the Poincar\'{e}-map $T$ on $\mathcal{S}$ are shown in blue, starting at the initial position $\bm{r}_0$ as described in option 2 (Tropic of Cancer) at the start of section \ref{sec:explosion}. In each panel, 
      the initial velocity $\bm{v}_0^{(k)}$ is given by  \eqref{initial_velocities}, according to the value of $k$ indicated. Here, initial velocities are $v_0 \sim \SI{7141.69}{m/s}$.  Each Poincar\'{e} map orbit shown represents $\SI{39993}{}$ crossings of the section $\mathcal{S}$.  The red dots (representing a sample of the blue orbit) show the Poincar\'{e} orbit every 205 steps, as used for the construction of the transition matrix $P$ in \eqref{ulameqn}.} 
     \label{fig:Poincaré:maps-TC}
 \end{figure}
\begin{figure}
     \centering
     \includegraphics[scale=0.2]{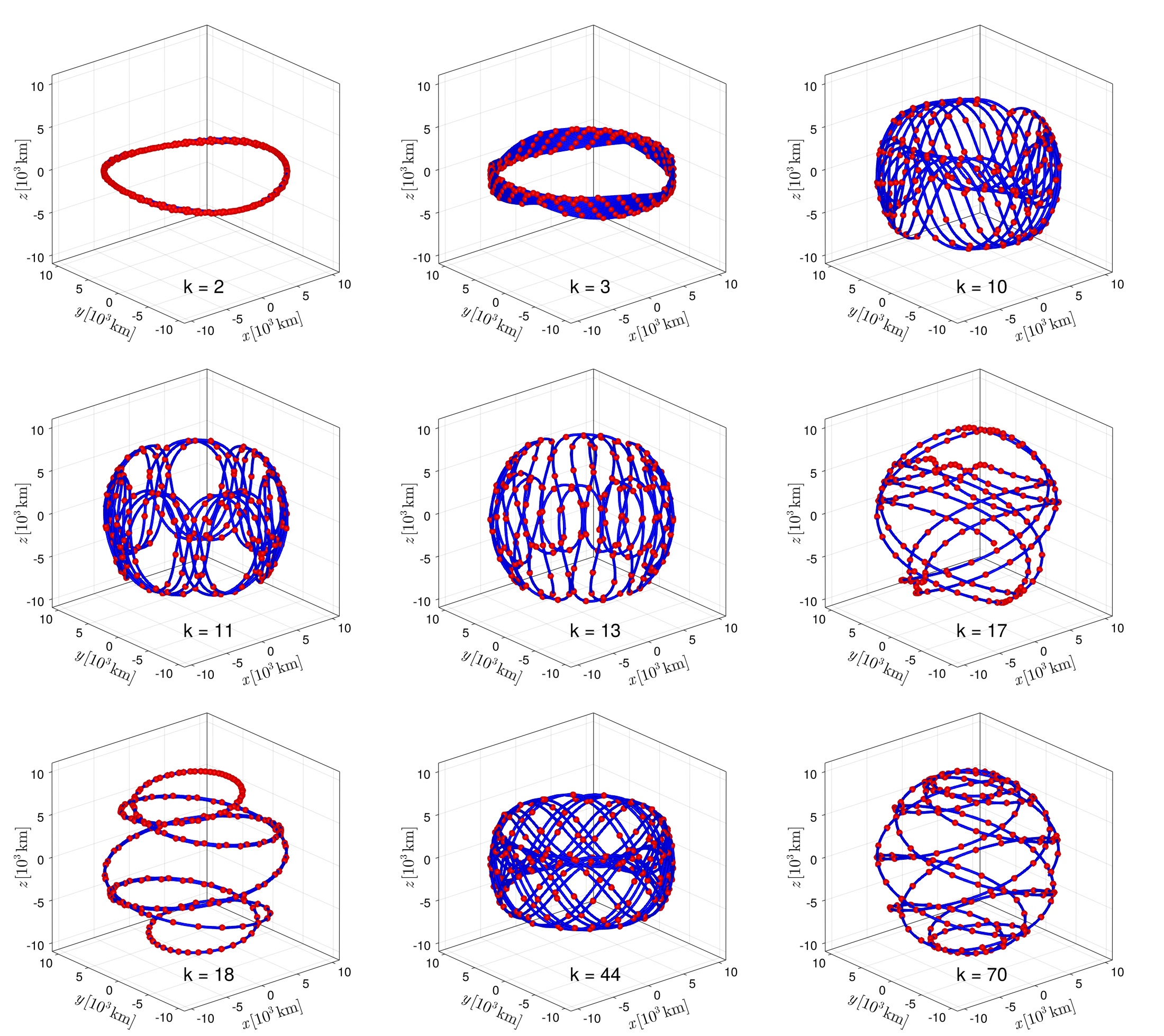}
     \caption{Orbits of the projection of the Poincar\'{e}-map $T$ on $\mathcal{S}$ are shown in blue, starting at the initial position $\bm{r}_0$ as described in option 3 (equator) at the start of section \ref{sec:explosion}. In each panel, the initial velocity $\bm{v}_0^{(k)}$ is given by  \eqref{initial_velocities}, according to the value of $k$ indicated. Here, initial velocities are $v_0 \sim \SI{7141.69}{m/s}$.   Each Poincar\'{e} map orbit shown represents $\SI{40011}{}$ crossings of the section $\mathcal{S}$. The red dots (representing a sample of the blue orbit) show the Poincar\'{e} orbit every 205 steps, as used for the construction of the transition matrix $P$ in \eqref{ulameqn}.} 
     \label{fig:Poincaré:maps-EQ}
 \end{figure}
One can see from Figures \ref{fig:Poincaré:maps-AC}--\ref{fig:Poincaré:maps-EQ} that the motion of these orbits is very slow (neighbouring blue points are almost indistinguishable).
Thus, any subset of the section would be close to invariant under $\Pi_{\mathcal{S}}\circ T\circ\Pi_\mathcal S^{-1}$.
For this reason, we use $n^*$ iterates to compare a subset $A\subset \mathcal{S}$ with $\Pi_\mathcal{S}\circ (T^{n^*})^{-1}\circ \Pi_\mathcal{S}^{-1}A$, where we lift $A$ into $\mathcal{S}\times\mathbb{R}^3$, creating a uniform distribution of velocities as described in \S\ref{sec:PF}, apply the inverse Poincar\'e map $n^*$ times, and then project out the velocities to return to positions on $\mathcal S$.
We use the approach of \cite{FROYLAND2005PD}, which attempts to find sets $A\subset \mathcal{S}$ whose almost-invariance ratio
\begin{equation*}
    \frac{\mu\left(A\cap (\Pi_\mathcal{S}\circ (T^{n^*})^{-1}\circ \Pi_\mathcal{S}^{-1})A\right)}{\mu(A)}\approx 1,
    \end{equation*}
where $\mu$ is the long-term distribution of orbits of $\Pi_\mathcal{S}\circ T^{n^*}\circ \Pi_\mathcal{S}^{-1}$ on $\mathcal{S}$.

Let $p\in\mathbb{R}^N$ denote the left eigenvector of the Ulam matrix $P$ corresponding to the eigenvalue 1, with $p$ normalised so that $\sum_i p_i=1$.
Because $p$ is the stationary distribution of the Markov chain $P$ and this Markov chain is a small random perturbation \cite{Khasminskii63, kifer1974small, froyland1995constructing} of $\Pi_\mathcal{S}\circ T^{n^*}\circ\Pi_\mathcal S^{-1}$, 
as $N\to\infty$ the probability measure $\mu_N$ defined by 
$$\mu_N(A)
=\sum_{i=1}^N p_i\cdot\frac{{\rm area}(A\cap S_i)}{{\rm area}(S_i)}$$
converges weakly to a $\Pi_\mathcal{S}\circ T^{n^*}\circ\Pi_\mathcal S^{-1}$-invariant measure $\mu_\infty$.
We assume that $\mu_\infty=\mu$ is the invariant measure that describes the long-term distribution of orbits on $\Pi_\mathcal{S}\circ T^{n^*}\circ\Pi_\mathcal S^{-1}$ on $\mathcal S$.
In this case, the value $p_i$ may also be interpreted as the approximate relative frequency with which orbits of $\Pi_\mathcal{S}\circ T^{n^*}\circ\Pi_\mathcal S^{-1}$ visit $S_i$, $i=1,\ldots,N$.

We will use a spectral heuristic and to enhance the optimality properties of this heuristic we form the matrix $\hat P_{ij}:=p_jP_{ji}/p_i$, 
which represents the conditional transition probabilities for the Markov chain governed by $P$, but in reverse time \cite{kemeny1960finite}.
The matrix 
\begin{equation}
    \label{Mdefn}
    M_{ij}:=(P_{ij}+\hat P_{ij})/2
\end{equation}
is row-stochastic and satisfies $pM=p$.
Thus, $M$ is the transition matrix of a Markov chain with the same stationary measure as $P$ (namely $p$), and $M$ is additionally invariant under time-reversal.
Further, $M$ is symmetric under the inner product $\langle {u},{v}\rangle_{\bm p}:=\sum_i u_iv_ip_i$, and this symmetry provides the correct optimality properties \cite{FROYLAND2005PD,Gary_chapter2014}.
Due to the symmetry, $\sigma(M)\subset [-1,1]$ and all eigenvectors are real.

We now explain this spectral heuristic and optimality property in greater detail.
A theoretically cleaner aim is to maximise the quantity \cite{Gary_chapter2014}
\begin{equation*}
    \varrho_0(A):= \frac{\mu\left(A\cap (\Pi_\mathcal{S}\circ (T^{n^*})^{-1}\circ \Pi_\mathcal{S}^{-1})A\right)}{\mu(A)}+ \frac{\mu\left(A^c\cap (\Pi_\mathcal{S}\circ (T^{n^*})^{-1}\circ \Pi_\mathcal{S}^{-1})A^c\right)}{\mu(A^c)},
    \end{equation*}
 where $A^c$ is the complement of $A$ on $\mathcal{S}$.
For a fine partition of $\mathcal{S}$, suppose that $A=\bigcup_{i\in I\subset \{1,\ldots,N\}}S_i$.
The quantity $\varrho_0(A)$ is approximated by 
\begin{equation*}
    \varrho(A):=\frac{\sum_{i\in I, j\in I} p_iP_{ij}}{\sum_{i\in I}p_i}+\frac{\sum_{i\in I^c, j\in I^c} p_iP_{ij}}{\sum_{i\in I^c}p_i}=\frac{\sum_{i\in I, j\in I} p_iM_{ij}}{\sum_{i\in I}p_i}+\frac{\sum_{i\in I^c, j\in I^c} p_iM_{ij}}{\sum_{i\in I^c}p_i},
    \end{equation*}
and so we now wish to solve the discrete optimisation problem
\begin{equation*}
    \label{discopt1}
\max_{I\subset\{1,\ldots,N\}} \varrho\left(\bigcup_{i\in I}S_i\right).
\end{equation*}
Representing the index sets $I$ and $I^c$ as a difference of indicators in $\{1,\ldots,N\}$, namely $b=\mathbf{1}_I-\mathbf{1}_{I^c}$
we see that to determine $A$ and $A^c$ we need to determine $b\in\{-1,1\}^N$.
One can show, through further manipulations\footnote{See p181 of \cite{Gary_chapter2014}, where $\mathbf{L}_\epsilon$ corresponds to $P$, $\mathbf{Q}_\epsilon$ corresponds to $M$, and $\mu$ corresponds to $p$.} that 
if we enlarge the domain of $b$ from $\{-1,1\}^N$ to $\mathbb{R}^N$, we obtain the relaxed optimisation problem 
$$\max_{b\in\mathbb{R}^N} \left\{\frac{\langle Mb,b\rangle_p}{\langle b,b\rangle_p}: \langle b,\mathbf{1}\rangle_p=0\right\}.$$
This optimisation problem is solved exactly by the second right eigenvector of $M$, denoted by $u^{(2)}$, with eigenvalue $\lambda_2$.
This eigenvector is signed and because of the above relaxation we may assign $A=\bigcup_{i: u^{(2)}_i\ge 0}S_i$ and $A^c=\bigcup_{i: u^{(2)}_i< 0}S_i$ as a heuristic choice for $A$.
This effectively corresponds to $b_i=1$ when $u^{(2)}_i\ge 0$ and $b_i=-1$ when $u^{(2)}_i<0$;  one could further maximise over the above cut value of 0.
One has the \emph{a priori} bounds for sets $A$ formed from unions of partition elements:
$$2-2\sqrt{2(1-\lambda_2)}\le \max_{A\subset \mathcal{S}}\varrho(A)\le 1+\lambda_2.$$
Thus, if $\lambda_2$ is close to 1, we expect $\varrho(A)$ to be close to its maximum value of 2.
All of the above considerations can also be made in non-discrete form, see \cite{Gary_chapter2014}.

\begin{figure}
	\centering
 	\begin{subfigure}[]{0.45\linewidth}
		\centering
\includegraphics[scale=0.11]{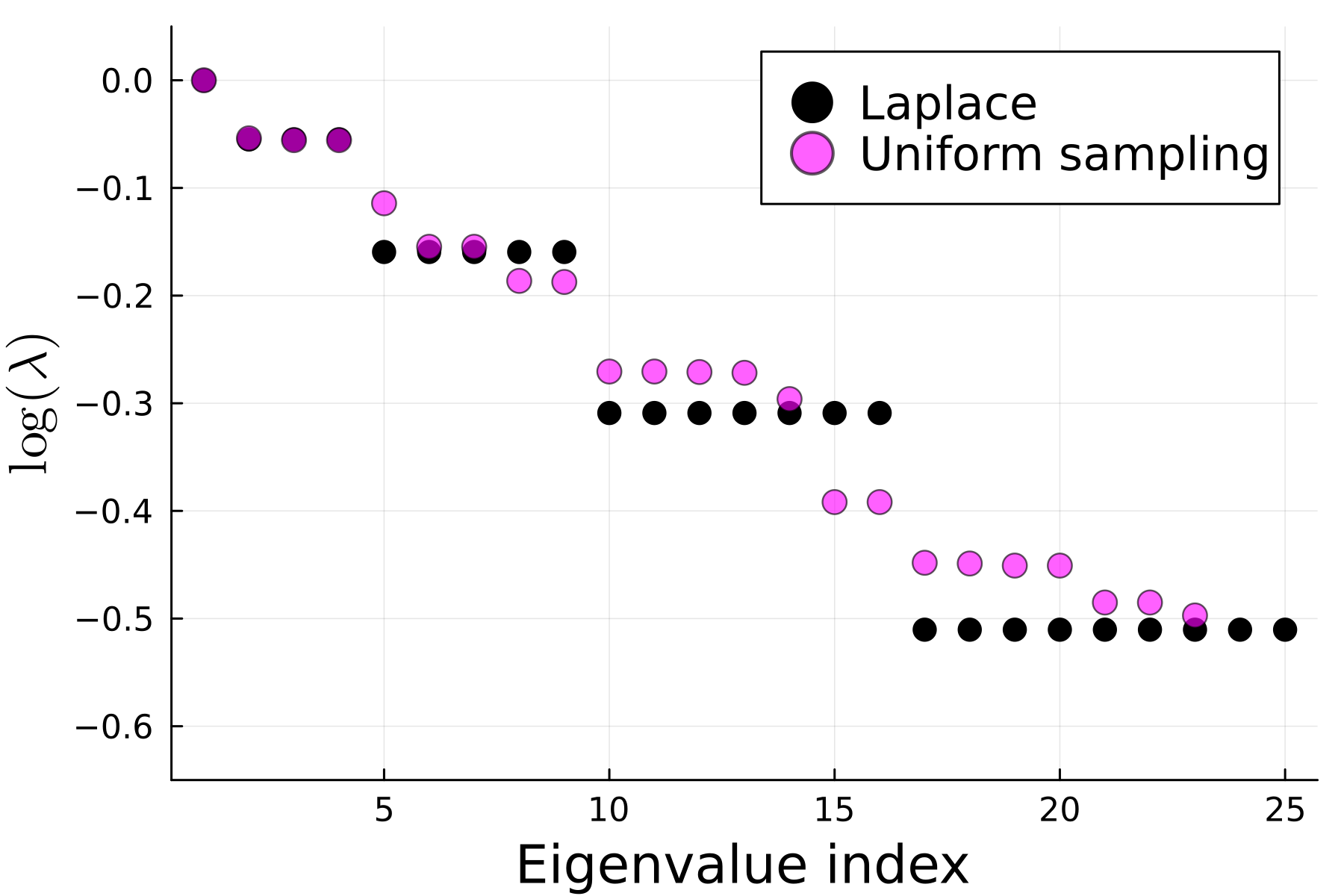}
	\end{subfigure} 
     	\begin{subfigure}[]{0.45\linewidth}
		\centering
\includegraphics[scale=0.11]{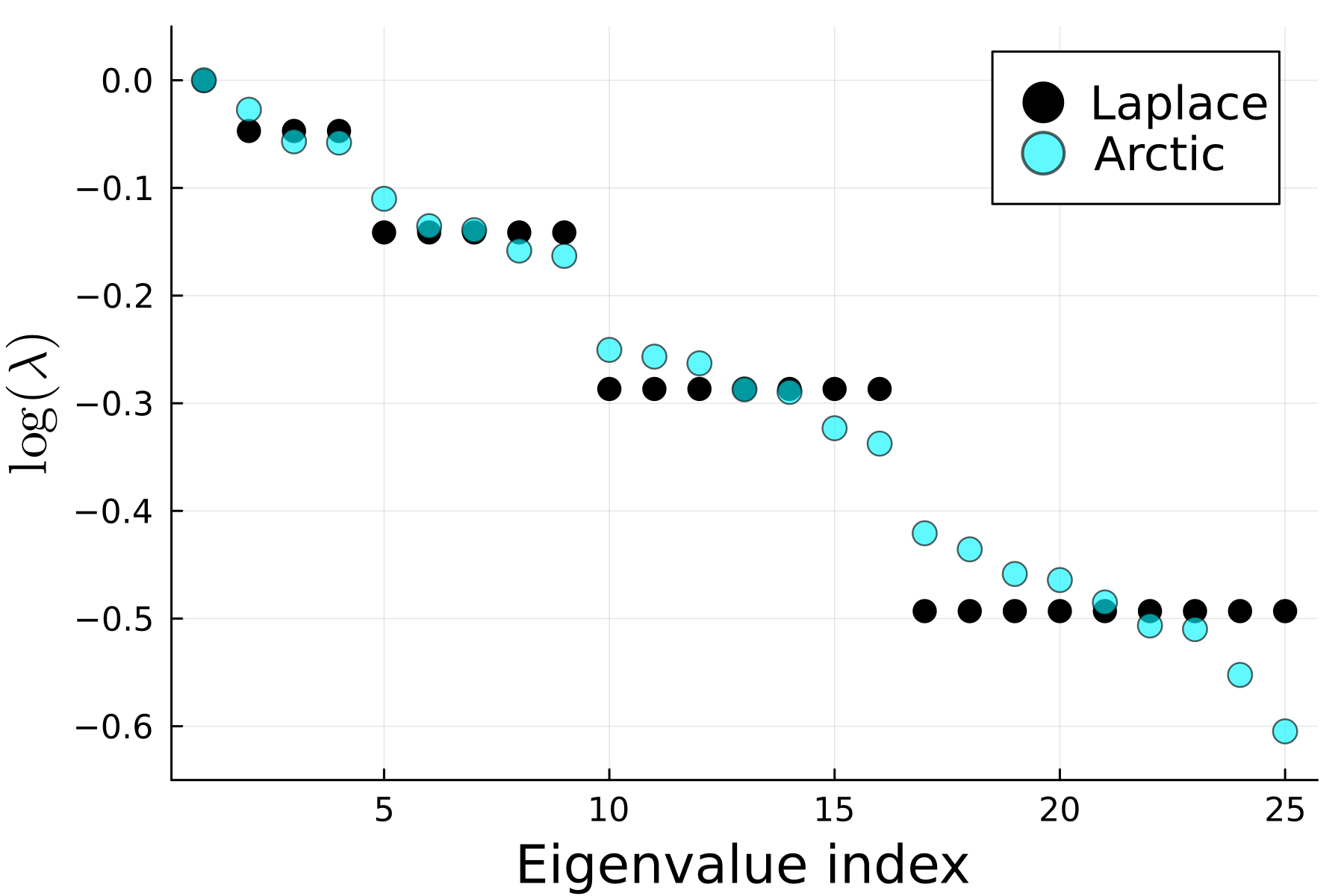}
	\end{subfigure} 
     	\begin{subfigure}[]{0.45\linewidth}
		\centering
\includegraphics[scale=0.11]{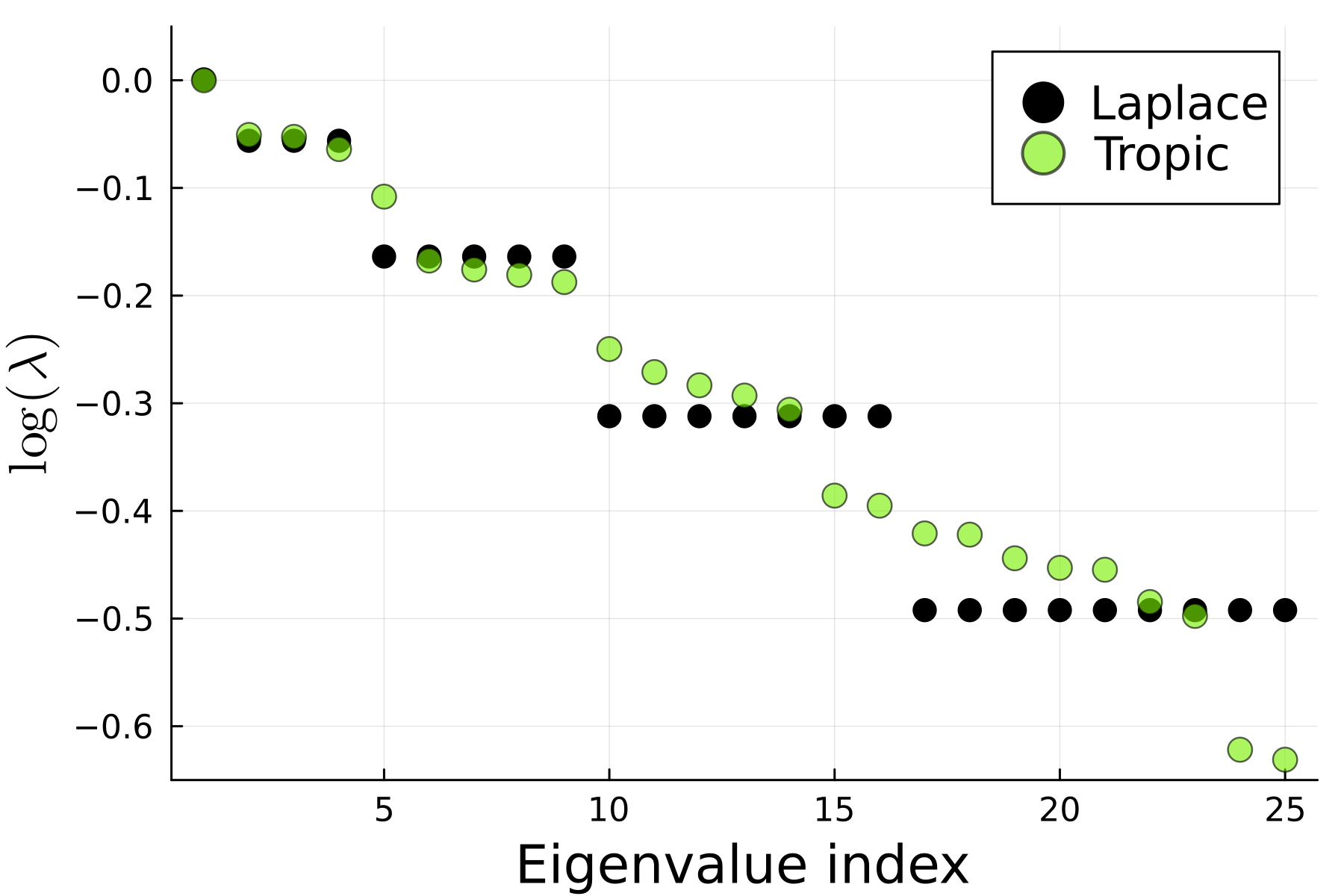}
	\end{subfigure} 
    	\begin{subfigure}[]{0.45\linewidth}
		\centering
\includegraphics[scale=0.11]{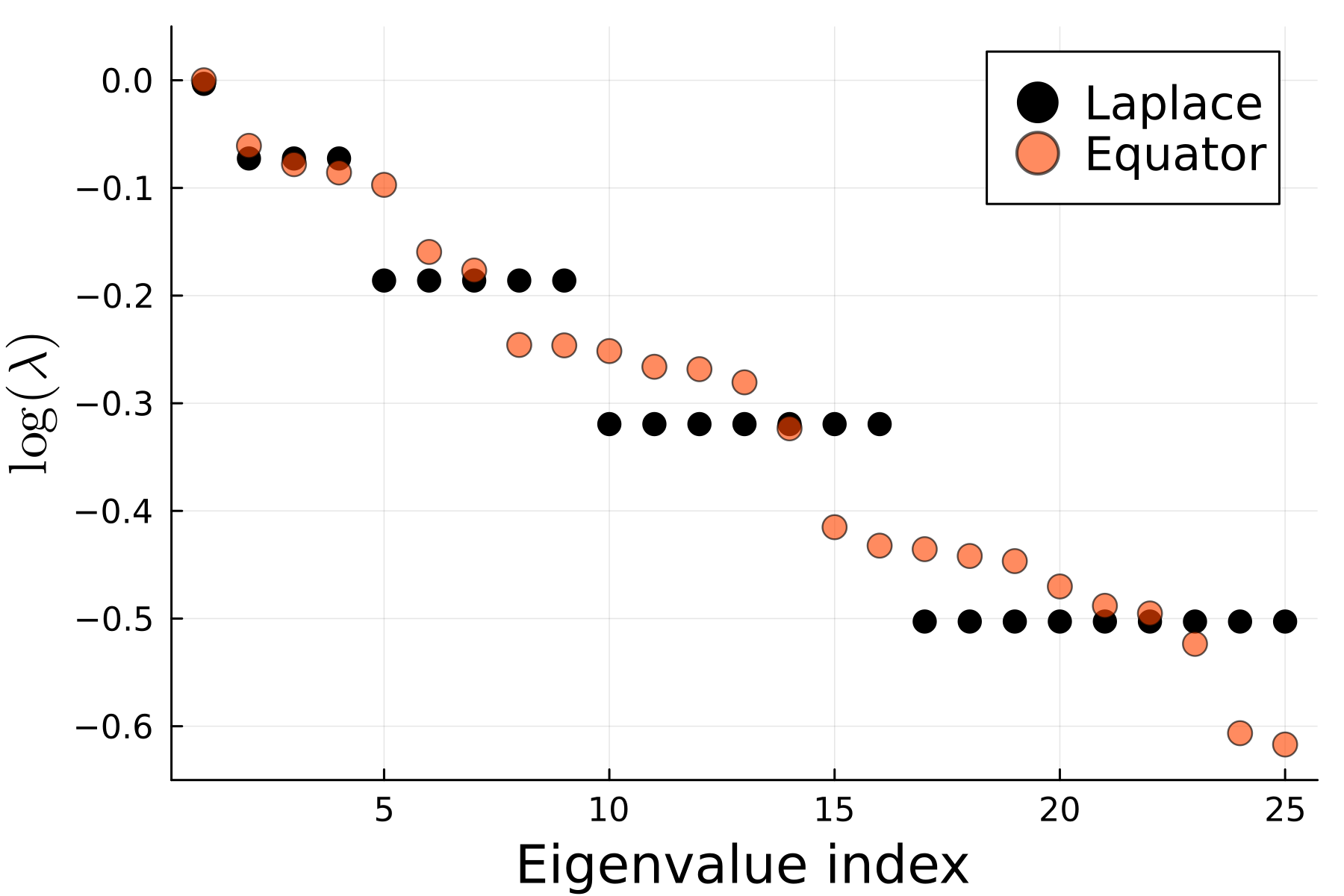}
	\end{subfigure} 
    \caption{\textit{Top left: }The logs of the leading 25 eigenvalues of the matrix $M$ defined in \eqref{Mdefn} for trajectories initialised in the uniform sampling, and computed with $n^*=205$. The Laplace--Beltrami eigenvalues on the sphere have been fitted to the eigenvalues of $M$ with a third-order polynomial to aid comparison with the Laplace--Beltrami eigenvalues arising from pure diffusion. \textit{Top right: } As for the top left panel, but for trajectories initialised on the Arctic Circle. \textit{Bottom left:} As for the top left panel, but for trajectories initialised on the Tropic of Cancer. \textit{Bottom right:} As for the top left panel, but for trajectories initialised on the equator.}
    \label{fig:comparison_laplace_eigenvalues}
    \end{figure}

Now we turn to the choice of $n^*$.
If $n^*$ were chosen very low, for example $n^*=1$, only transitions between spatially adjacent partition elements $S_i$ would be allowed, and the dominant dynamics in the Markov chain governed by $M$ would be a reversible diffusion process on the discretisation of $\mathcal{S}$. 
Therefore the eigenvalues of $M$ should be approximately scaled versions of the eigenvalues of $\exp(\Delta)$, where $\Delta$ is the Laplace-Beltrami operator on the Riemannian manifold $\mathcal{S}$.
The corresponding eigenvectors of $M$ would therefore approximate the leading spherical harmonics on $\mathcal{S}$.
Because there is no interesting dynamics in such eigenvectors, when using a larger $n^*\gg 1$ in our experiments, we will use this comparison with the Laplace-Beltrami spectrum and spherical harmonics as a way to gauge nontrivial dynamical effects.
For reference, the eigenvalues of $\Delta$ on the unit sphere are $-\ell(\ell+1)$ with multiplicity $2\ell+1$, $\ell=0,1,2,\ldots$; see Figure \ref{fig:comparison_laplace_eigenvalues}.
Thus, the eigenvalues of $\exp(\Delta)$ lie in $[0,1]$, corresponding to the range of positive eigenvalues of the matrix $M$.

The final step of the algorithm uses the SEBA algorithm \cite{Froyland2019CNSNS} to turn a collection of eigenvectors into a collection of subsets of $\mathcal{S}$.
The almost-invariant sets are encoded in the leading eigenvectors (large positive values and large negative values correspond to distinct almost-invariant sets) but typically this information is encoded in  ``mixed'' way and requires nontrivial disentanglement. 
This disentanglement is the purpose of the SEBA algorithm, which identifies an orthogonal rotation that brings each individual eigenvector into an approximately binary vector, where the support of each (rotated) SEBA vector contains a (now easily identifiable) almost-invariant set.
Importantly, SEBA does not necessarily construct a partition of $\mathcal{S}$ and often returns a packing of $\mathcal{S}$ that consists solely of almost-invariant sets.

To select a suitable number of vectors to input to SEBA, one may look for gaps in the spectrum.
Rather than looking for gaps in the raw spectrum, using a Weyl heuristic it is often better to look for gaps in a weighted logarithmic scaling, plotting $(\log \lambda_\ell)/(\ell-1)$ against $\ell$ for $\ell = 2,\ldots, L$, and selecting the largest drops from $\ell$ to $\ell+1$ \cite{Froyland2019CNSNS}.
Using the SEBA vectors themselves provides even more information than the eigenvalues.
If the disentangling of the eigenvectors into SEBA vectors has been successful, the SEBA vectors should take values between 0 and 1.
Large negative entries in SEBA vectors indicate poor disentangling.
Thus, one may exhaustively form SEBA vectors using eigenvectors $u^{(1)},\ldots,u^{(\ell)}$ for $\ell=2,\ldots,L$, and consider the cumulative magnitudes of minimal entries of the SEBA vectors.
One seeks local minima (ideally all zero minima) for good choices of $\ell$ \cite{Froyland2019CNSNS}.
Code to automate this computation is available in Julia and Matlab at \url{https://github.com/gfroyland/SEBA} (MinValStackedPlot).
Our algorithm for constructing almost-invariant sets is as follows:

\noindent\paragraph{Algorithm 1}
\begin{enumerate}
    \item Compute $P$ as per \eqref{ulameqn}, and construct $M$ as above.
    \item Compute the $L$ largest eigenvalues of $M$, denoted $1=\lambda_1\ge\cdots\ge\lambda_L\ge 0$, and corresponding eigenvectors $u^{(\ell)}$, $\ell=1,\ldots,L$.
    \item 
    \begin{enumerate}
        \item \textit{Simple option:}
    for each $\ell=2,\ldots,L$ ($\ell$ represents the number of almost-invariant sets) insert $u^{(1)},\ldots,u^{(\ell)}$ into SEBA to obtain $\ell$ SEBA vectors $s^{(1)},\ldots,s^{(\ell)}$. 
    Select values of $\ell$ for which $\sum_{j=1}^\ell |\min_{1\le i\le N} s^{(j)}_i|$ is zero or a local minimum in $\ell$.
    \item \textit{Advanced option:}
for each $\ell=2,\ldots,L$ ($\ell$ represents the number of almost-invariant sets), run over $\ell'$ in the range $\ell\le\ell'\le L$ ($\ell'$ is the number of eigenvectors used), and for each $(\ell,\ell')$ pair insert $u^{(1)},\ldots,u^{(\ell')}$ into SEBA and retain the first $\ell$ SEBA vectors $s^{(1)},\ldots,s^{(\ell)}$, in the ordering output by the SEBA algorithm. 
    Select value pairs $(\ell,\ell')$ for which $\sum_{j=1}^\ell |\min_{1\le i\le N} s^{(j)}_i|$ 
    is zero or a local minimum in $\ell'$ .
    Note that this option (b) collapses to option (a) if we force $\ell'=\ell$.
    \end{enumerate}
    \item For each selected $\ell$ in the previous step, we construct a packing of $\mathcal{S}$ into $\ell$ subsets defined by assigning each quadrilateral  to the almost-invariant set corresponding to its maximal SEBA value, i.e.\ $A_j:=\bigcup\{S_i: 0<s_i^{(j)}=\max_{1\le j'\le \ell} s^{(j')}_i, i=1,\ldots,N\}$, $j=1,\ldots,\ell$.
    The unassigned set $U:=\bigcup\{S_i: \max_{1\le j\le \ell} s^{(j)}_i\le 0, i=1,\ldots,N\}$ consists of quadrilaterals with all associated SEBA values being zero or negative.
\end{enumerate}



\section{Numerical results} 
\label{sec:numerics}

\subsection{Computational details for trajectory simulation}\label{sec:computational_trajectory}

The equations of motion are integrated in Julia using the \verb"DifferentialEquations.jl" package \cite{rackauckas2017differentialequations}, formulated as a second-order ODE problem. Time integration is performed with the eighth-order Kahan--Li \cite{kahanli} symplectic Runge--Kutta scheme using a fixed timestep $dt=10~\si{s}$, which ensures good long-term stability of the trajectories. Since each trajectory evolves independently, the set of initial conditions is integrated using the \verb"EnsembleThreads()" algorithm, allowing each trajectory to be integrated independently on separate CPU threads. 
This parallelisation significantly reduces the total time when integrating large ensembles of trajectories. 
A \verb"ContinuousCallback()"  function detects inward intersections with the section $\mathcal{S}$.
When an inward crossing occurs, the solver interpolates and records the event time, the crossing point on $\mathcal{S}$, and the velocity at crossing.

\subsection{Experimental setup}\label{sec:experimental_setup}

The parameters needed to select initial conditions based on Keplerian motion are:
\begin{itemize}
    \item \(R_0 = R_\text{E} + h\) ($=9.378137\times 10^3$~km) is the radius of $\mathcal{S}_0$, with \(h = \SI{3.0e6}{m}\) and \(R_\text{E}\) the Earth's radius;  
    \item  $R=R_0+\SI{5.0e5}{m}$ ($=9.878137\times 10^3$~km)   is the radius of $\mathcal{S}$;
    \item  \( e_0 = 0.2 \),  initial eccentricity: hence  $v_0 \sim \SI{7141.69}{m/s}$ using \eqref{initial_speed}.
\end{itemize}

Below we describe two distinct procedures for selecting initial conditions. In both cases, the trajectories resulting from each initial condition are computed over a time of \SI{16}{JY} (a Julian year \lq\lq JY\rq\rq\ is equivalent to  \SI{365.25}{days} 
of \SI{86 400}{s} each \cite{vallado2013fundamentals}). 

\subsubsection{Uniform initialisation}
\label{sec:uniform}
Referring to 1.(a) in section \ref{sec:Ulam}, we choose $\rho'=4$, which leads to $12\rho'^2=192=J$ initial positions, approximately uniformly distributed on $\mathcal{S}_0$.
Then, following point 2.\ in section \ref{sec:Ulam}, we choose $K=9$ directions per position as in  \eqref{initial_velocities}, leading to a total of $JK=1728$ initial conditions. Furthermore, in this case only, we opt to simplify the assumption on the initial speed variation by setting $V_{-} = V_{+} =v_0$.

We now describe how we choose the number of iterates $n^*$ of the Poincar\'e map $T$ that we use to construct the matrix $P$ in \eqref{ulameqn}.
For each of the $JK$ initial conditions,  at each return to $\mathcal{S}$ we record position, velocity, and time.  The  total number of returns to $\mathcal{S}$ for a given trajectory ranges from $\SI{39903}{}$ to $\SI{40011}{}$ with a mean across all trajectories of $\bar{\nu}\approx\SI{39974}{}$ returns.  Because each orbit has length \SI{16}{JY}, this corresponds to a mean return time of  $\bar\tau\approx\SI{12631}{s}$.

Ulam's method relies on nontrivial motion of trajectories on $\mathcal{S}$ relative to the diameter of the partition elements $S_i$.
From \eqref{ulameqn} one can see that if the motion induced by $T^{n^*}$ is small relative to the partition element diameters, the matrix $P$ will be close to an identity matrix, carrying little information.
We found that one month of trajectory integration results in sufficient motion of the corresponding Poincar\'e map.
One month of integration time corresponds to $30\times \SI{86400}{s}$ and $(30\times\SI{86400}) / \bar\tau\approx 205$ returns.
With the resolution $\rho=16$ used in our experiments Figure \ref{fig:healpix_ic_AC}(right) shows that $n^*=205$ steps of the Poincar\'e map produces a motion on $\mathcal{S}$ many times the diameter of partition elements.

\subsubsection{Explosion from a point}
\label{sec:explosion}
 In order to simulate an ``explosion'' event, we choose one initial position ($J=1$) with multiple initial velocities {with norm in the small range $[V_-,V_+]$ as defined in Sec. \ref{sec:initial_velocity_kepler}. In this case, we use $K=100$ trajectories per initial position.
We take a single initial position $\bm{r_0}=R_0 (\sin{\theta}, 0, \cos {\theta})$ at three latitudes and a common longitude $\phi=0$. 
\begin{enumerate}
    \item the Arctic Circle, at latitude \ang{66;33;50.8}  north of the equator, which corresponds to colatitude $\theta=\ang{90}-\ang{66;33;50.8}$; 
\item 
the Tropic of Cancer, at latitude \ang{23;26;09.2}  north of the equator, which corresponds to colatitude $\theta=\ang{90}-\ang{23;26;09.2}$; 
\item the equator, which corresponds to colatitude $\theta=\ang{90}$; 
\end{enumerate}
The initial velocities $\bm{v}_0^{(k)}$, $k=1,\ldots,K$ are then computed as in  \eqref{initial_velocities} and Poincaré orbits on $\mathcal{S}$ are then computed from trajectories for each initial condition $(\bm{r}_0,\bm{v}_0^{(k)})$, $k=1,\ldots,K$. Regarding the choice of $n^*$ we find that trajectories of length one month correspond to $n^*\approx 205, 206, 205$ returns for the Arctic, Tropic of Cancer, and Equatorial initialisations, respectively, and therefore, for the reasons described in the previous subsection, continue to use $n^*=205$ in our calculations.
  


\subsection{Discussion of results}\label{sec:discussion_results}

\subsubsection{Uniform initialisation} 

Figure \ref{fig:Eig_unif} displays the leading 16 eigenfunctions of the matrix $M$.
 \begin{figure}
 		\centering
\includegraphics[scale=0.05]{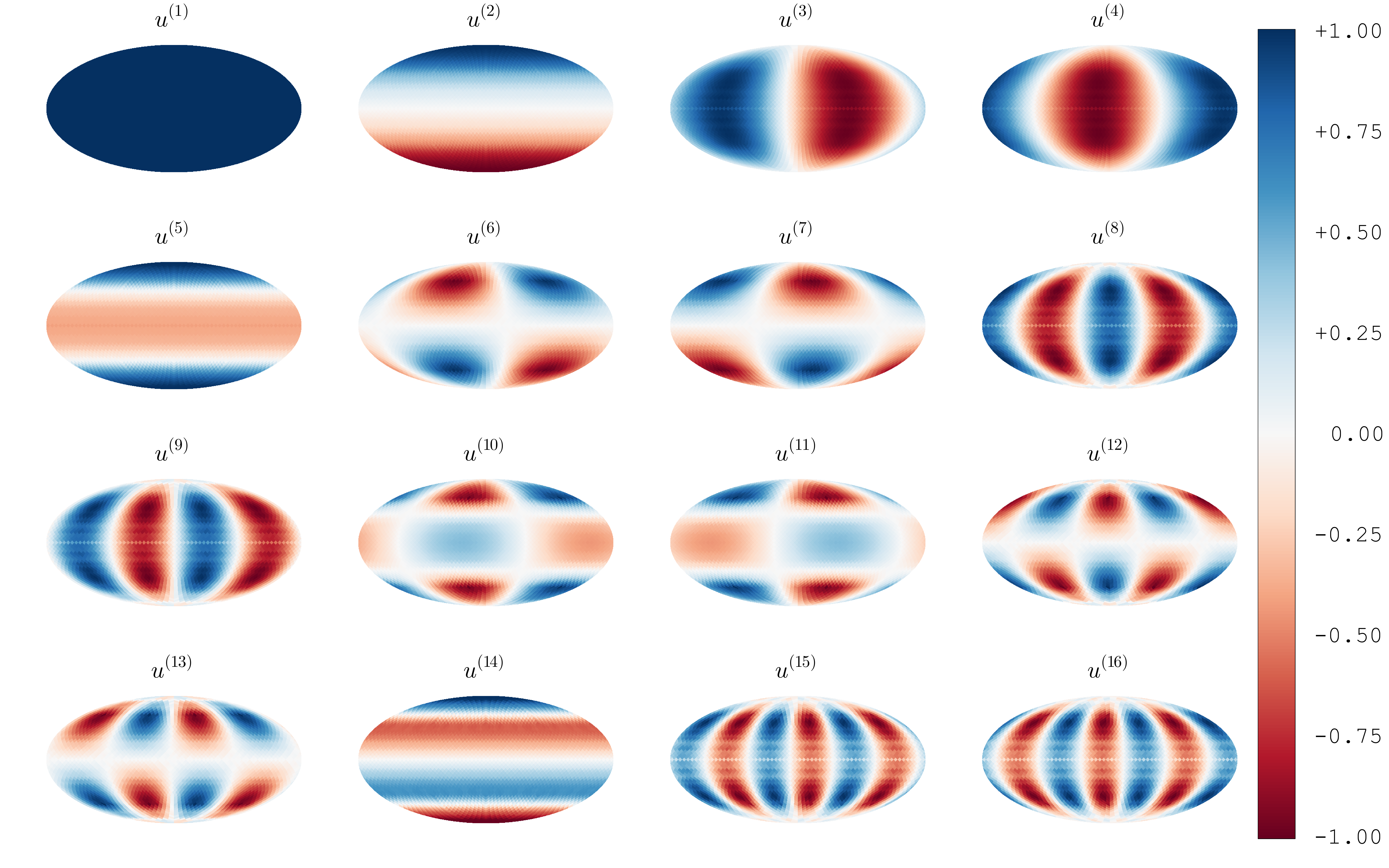}
 \caption{Uniform initial conditions sampling. Leading 16 eigenvectors $u^{(\ell)}$, $\ell=1,\ldots,16$ of the stochastic transition matrix $M$ when $n^*=205$.}
 \label{fig:Eig_unif}
	\end{figure}
We apply Algorithm 1, resulting in $\ell$ values of $2, 5, 8$, and 12. 
Figure \ref{fig:US_AIs}(upper) shows the vectors $s_\mathrm{max}$ with entries $s_{\mathrm{max},i}:=\max\{\max_{1\le j\le \ell} s^{(j)}_i,0\}$ 
for these values of $\ell$.
 \begin{figure}
 \centering
 \includegraphics[scale=0.03]{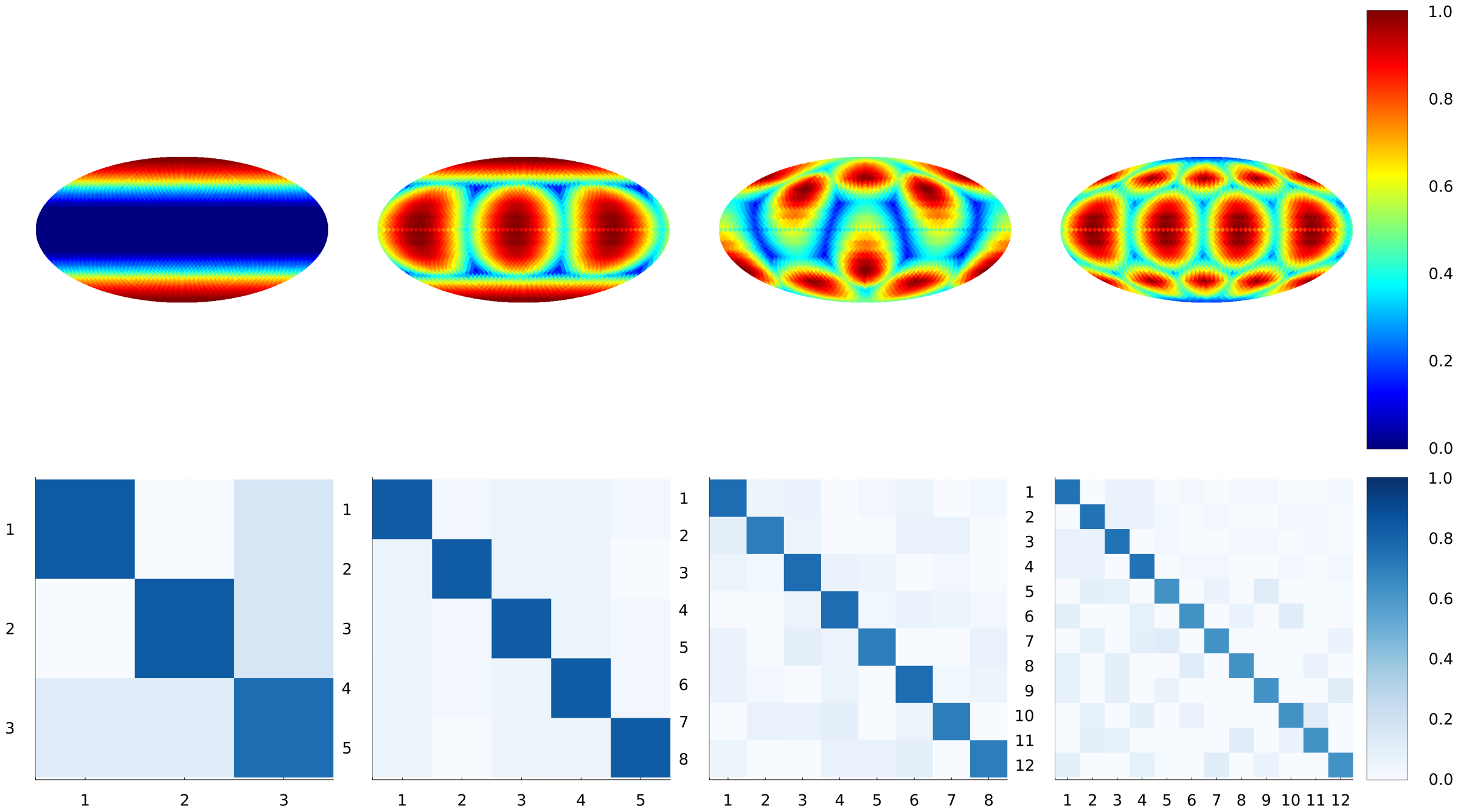}
     \caption{\textit{Upper row, left to right:} Uniformly sampled initial conditions. 2, 5, 8, 12 SEBA vectors, respectively, superimposed using the same number of eigenvectors from Figure \ref{fig:Eig_unif} as input. A larger value indicates stronger inclusion in an almost-invariant set. \textit{Lower row, left to right:} Corresponding aggregated transition matrices arising from $P$ and the supports of the almost-invariant sets in the upper row.}
    \label{fig:US_AIs}
\end{figure}
Each of the red regions corresponds to an individual almost-invariant set.
Defining the sets $A_j$ as in Algorithm 1, step 4, we may compute a coarse-grained representation of the conditional transition probabilities between pairs of the identified almost-invariant sets. 
Define the aggregated $\ell\times\ell$ stochastic transition matrix 
\begin{equation*}
\hat M_{jk} := \frac{\sum_{i:S_i\subset A_j, i':S_{i'}\subset A_k} p_iP_{ii'}}{\sum_{i: S_i\subset  A_j}p_i}\quad\mbox{for $j,k=1,\ldots,\ell$.}
\end{equation*} 
Note that the invariant measure of $\hat M$ is given by $\hat p$, where $\hat p_j := \sum_{i: S_i\subset A_j}p_i$, for $j=1,\ldots,\ell$;  i.e.\ $\hat p \hat M = \hat p$.
If the identified $\{A_j\}_{j=1}^\ell$ are almost-invariant sets, the matrix $\hat M$ should be diagonally dominant.
This is seen clearly in Figure \ref{fig:US_AIs}(lower). 
In the case of $\ell=2$, the two almost-invariant sets are seen in Figure \ref{fig:US_AIs}(upper left) in red, and do not partition the sphere, leaving a large equatorial region.
Whenever Algorithm 1 produces a collection of $\ell$ almost-invariant sets that do not partition the sphere, when creating the coarse-grained transition matrix $\hat M$, we assign the ``leftover'' part of the sphere to an additional coarse region with index $\ell+1$.
Thus, Figure \ref{fig:US_AIs}(lower left) is a $3\times 3$ matrix rather than a $2\times 2$ matrix. 
In the experiments in the next subsection, we proceed in the same way.

\subsubsection{Explosion from a point}

Figure \ref{fig:comparison_laplace_eigenvalues} compares the leading 25 eigenvalues of the matrix $M$ for the three separate latitude experiments, and compares them with scaled eigenvalues of the Laplace-Beltrami operator on a sphere.
We see that at high latitudes the eigenvalue structure (i.e.\ the sequence of gaps between groups of eigenvalues) tends to follow the eigenvalues of the Laplace--Beltrami operator, which describes a pure diffusion process, while at lower latitudes there are larger discrepancies.
This is possibly due to increasing J2 effect toward lower latitudes, which in Figures \ref{fig:Poincaré:maps-AC}, \ref{fig:Poincaré:maps-TC}, and \ref{fig:Poincaré:maps-EQ} manifests as increasing localisation of orbits.

Figures \ref{fig:Eig_AC}, \ref{fig:Eig_TC}, and \ref{fig:Eig_EQ} display the leading 16 eigenvectors of the matrix $M$ for the Arctic, Tropic, and Equatorial initialisations, respectively.
 \begin{figure}
 		\centering
\includegraphics[scale=0.05]{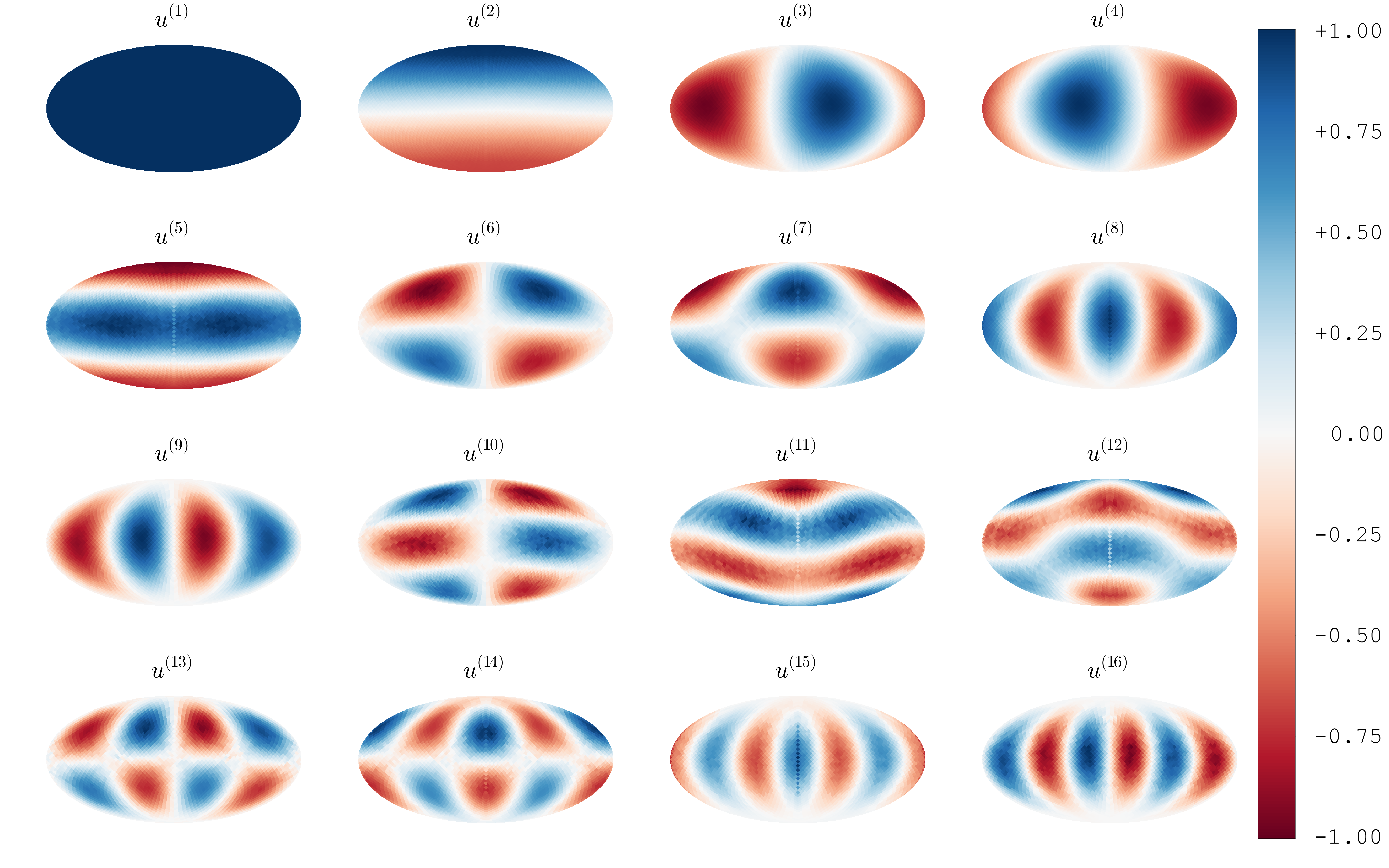}
 \caption{Arctic initial conditions sampling. Leading 16 right eigenvectors of $M$ when $n^*=205$.}
\label{fig:Eig_AC}
    \end{figure}
 \begin{figure}
 		\centering
\includegraphics[scale=0.05]{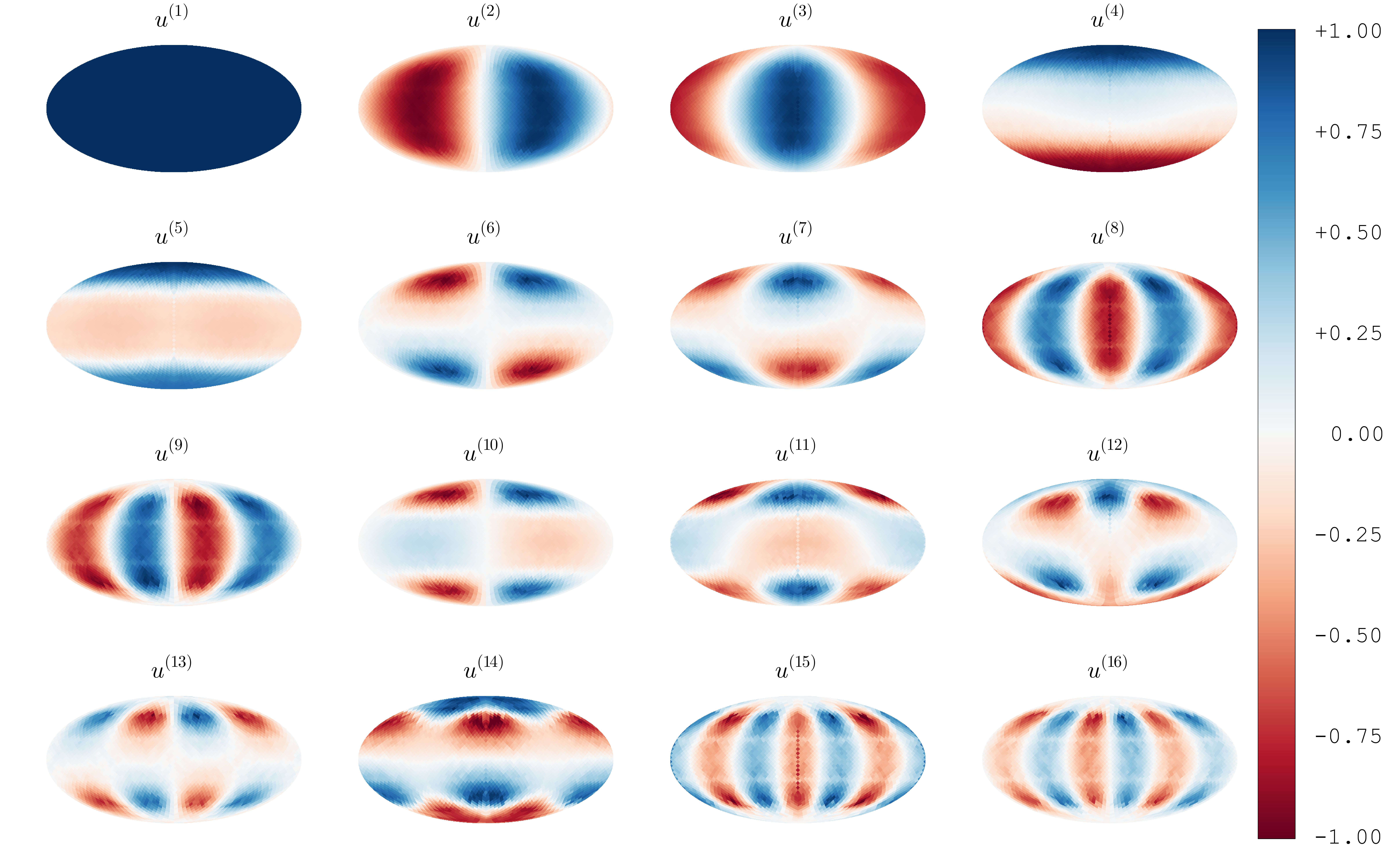}
 \caption{Tropic initial conditions sampling. Leading 16 right eigenvectors of $M$ when $n^*=205$.}
 \label{fig:Eig_TC}
	\end{figure}
 \begin{figure}
 		\centering
\includegraphics[scale=0.05]{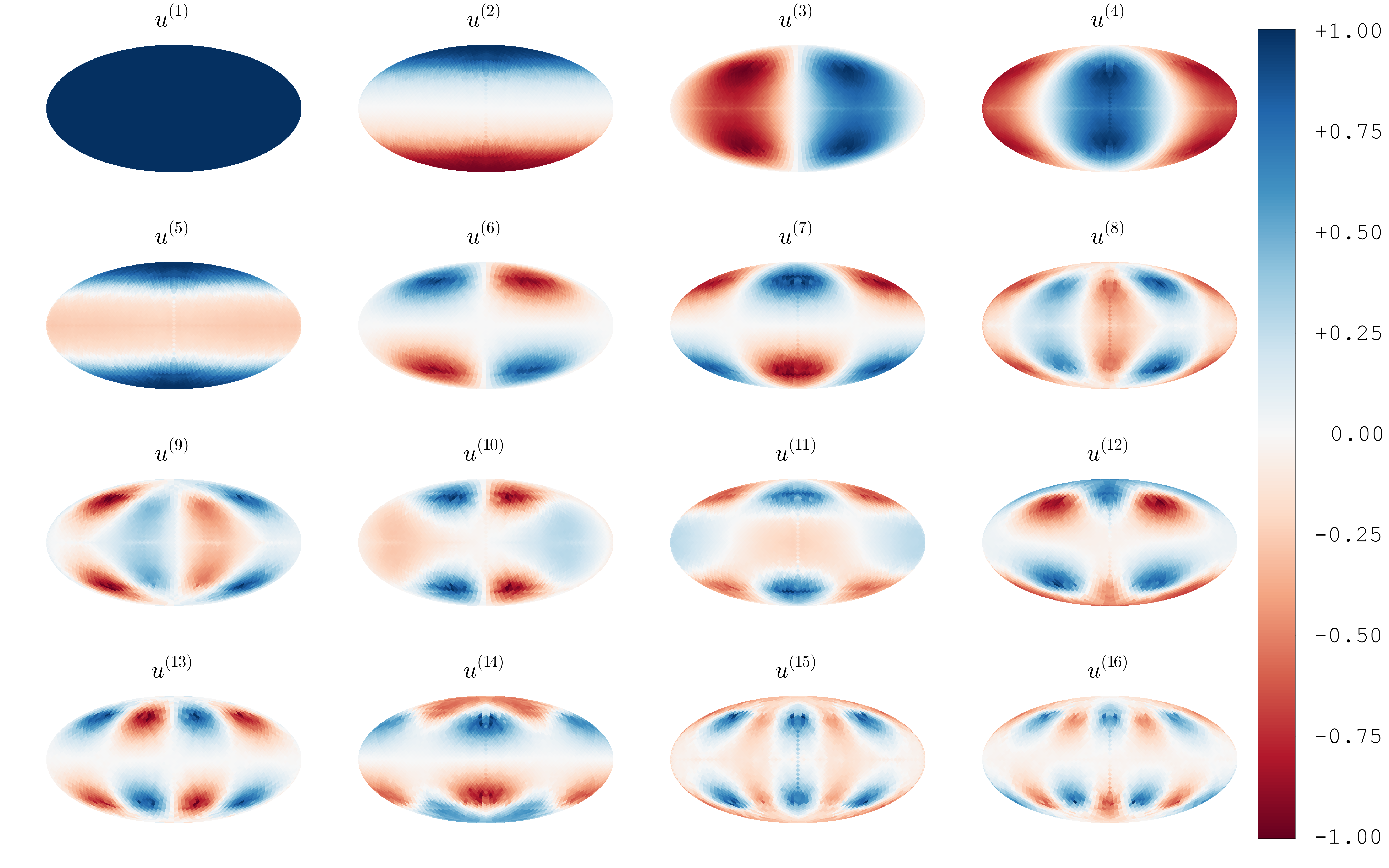}
 \caption{Equatorial initial conditions sampling. Leading 16 right eigenvectors of $M$ when $n^*=205$.}
 \label{fig:Eig_EQ}
	\end{figure}
In Figure \ref{fig:Eig_AC}, we mostly reproduce approximate spherical harmonics from order $\ell=0$ to $\ell=3$.
There are some obvious differences, for example, eigenvectors $u_{11}$ and $u_{12}$.
Consistent with our observations concerning the eigenvalues, the differences between the eigenvectors of $M$ and spherical harmonics become more pronounced as we move to the lower latitudes of the tropic and the equator;  see Figures \ref{fig:Eig_TC} and \ref{fig:Eig_EQ}.

We apply Algorithm 1 (using Step 3's simple option) to the explosive initialisation from the Arctic Circle and obtained $\ell$ values of $2, 5$, and $8$, similar to the uniform initialisation.
For the initialisations from the Tropic of Cancer and the Equator, we obtain $\ell$ values of $2$ and $5$, but not $8$. 
Nevertheless for consistent comparison, we plot the resulting SEBA vectors and corresponding aggregated transition matrices in Figures \ref{fig:2AIs}--\ref{fig:8AIs}.
 \begin{figure}
 \centering
 \includegraphics[scale=0.03]{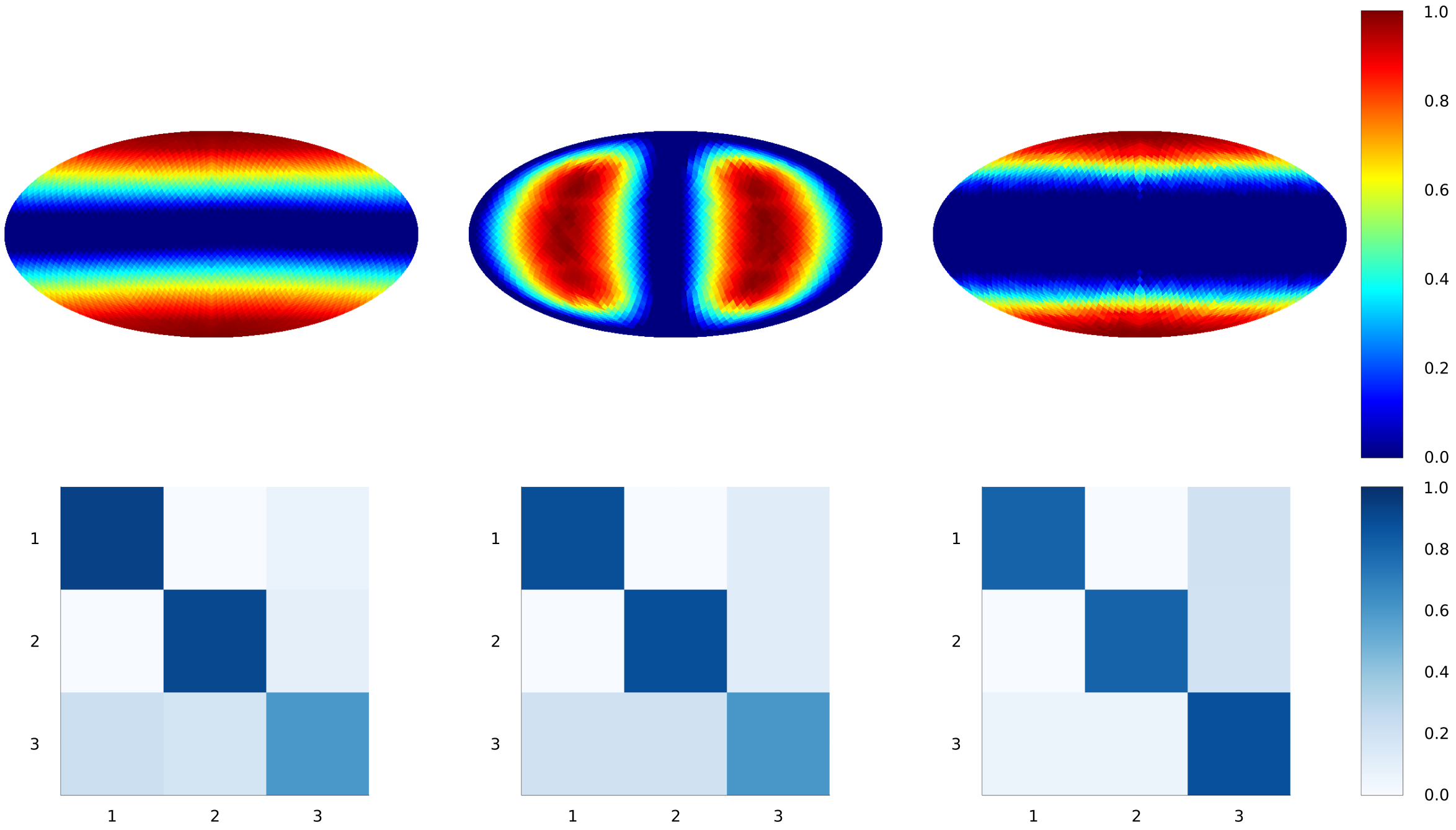}
 \caption{\textit{Upper row, left to right:} Arctic, Tropic of Cancer, and Equatorial initialisations. 2  SEBA vectors superimposed using the same number of eigenvectors from Figures \ref{fig:Eig_AC}-\ref{fig:Eig_EQ}, respectively, as input. A larger value indicates stronger inclusion in an almost-invariant set. \textit{Lower row, left to right:} Corresponding aggregated transition matrices arising from $P$ and the supports of the almost-invariant sets in the upper row.}
 \label{fig:2AIs}
\end{figure}
\begin{figure}
\centering
 \includegraphics[scale=0.03]{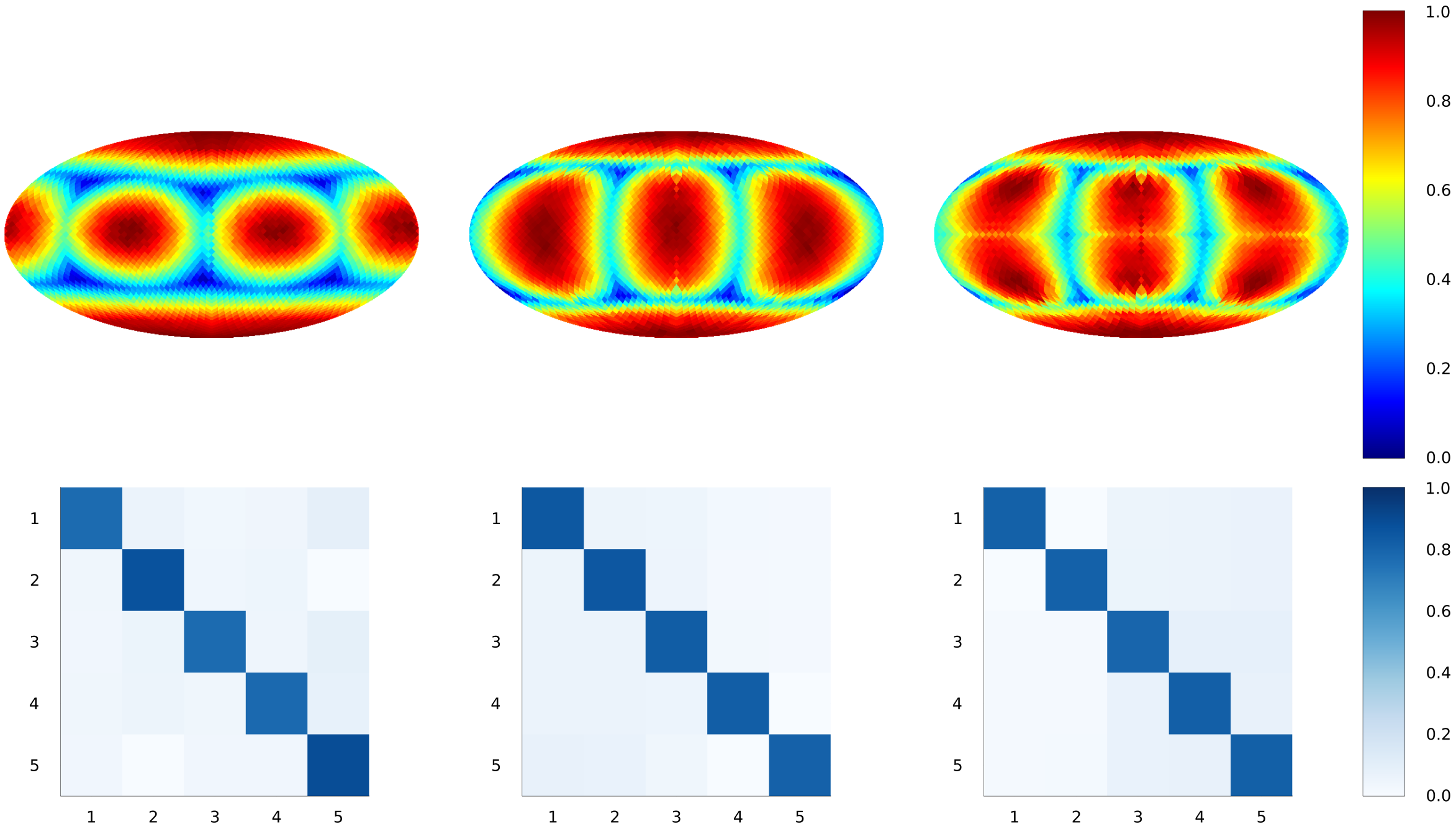}
       \caption{\textit{Upper row, left to right:} Arctic, Tropic of Cancer, and Equatorial initialisations. 5  SEBA vectors superimposed using the same number of eigenvectors from Figures \ref{fig:Eig_AC}-\ref{fig:Eig_EQ}, respectively, as input. A larger value indicates stronger inclusion in an almost-invariant set. \textit{Lower row, left to right:} Corresponding aggregated transition matrices arising from $P$ and the supports of the almost-invariant sets in the upper row.}  
    \label{fig:5AIs}
\end{figure}
\begin{figure}
\centering
 \includegraphics[scale=0.03]{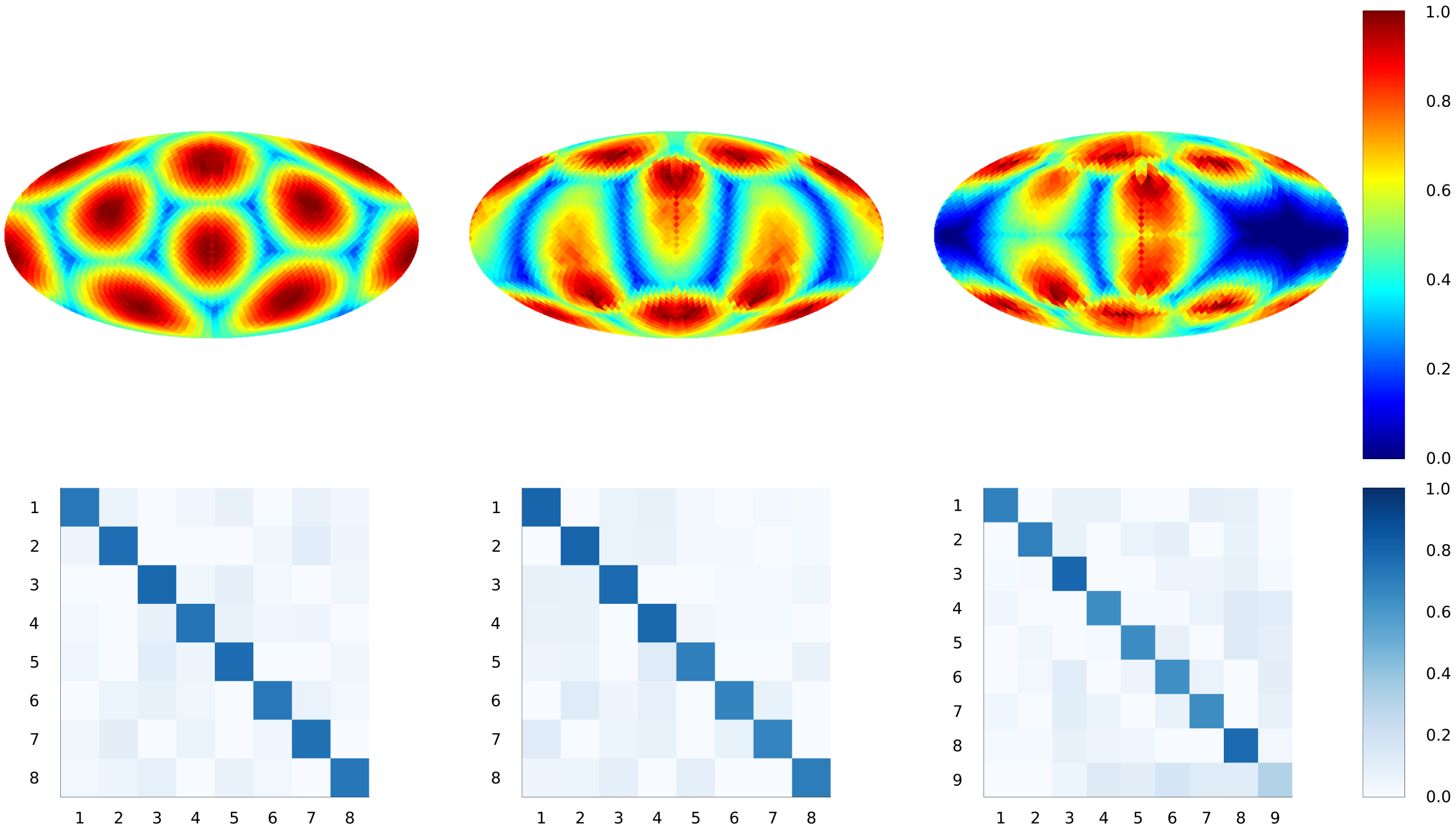}
      \caption{\textit{Upper row, left to right:} Arctic, Tropic of Cancer, and Equatorial initialisations. 8  SEBA vectors superimposed using the same number of eigenvectors from Figures \ref{fig:Eig_AC}-\ref{fig:Eig_EQ}, respectively, as input. A larger value indicates stronger inclusion in an almost-invariant set. \textit{Lower row, left to right:} Corresponding aggregated transition matrices arising from $P$ and the supports of the almost-invariant sets in the upper row.}  
    \label{fig:8AIs}
\end{figure}

In the case of the initialisations at the Tropic of Cancer and the Equator, as mentioned above we found that $\ell=8$ was not a local minimum of $\sum_{j=1}^\ell |\min_{1\le i\le N} s^{(j)}_i|$ (see Step 3, Algorithm 1 (simple option)), for $L=8$.
Therefore we moved to the advanced option of Step 3, Algorithm 1, and found local minima at $\ell'=12$ and $\ell'=11$ for the initialisations at the Tropic of Cancer and Equator, respectively. 
Figure \ref{fig:8AIs11_12} shows the results of extracting $\ell=8$ SEBA vectors from the leading $\ell'=12$ and $11$ eigenvectors. 
\begin{figure}
\centering
\includegraphics[scale=0.03]{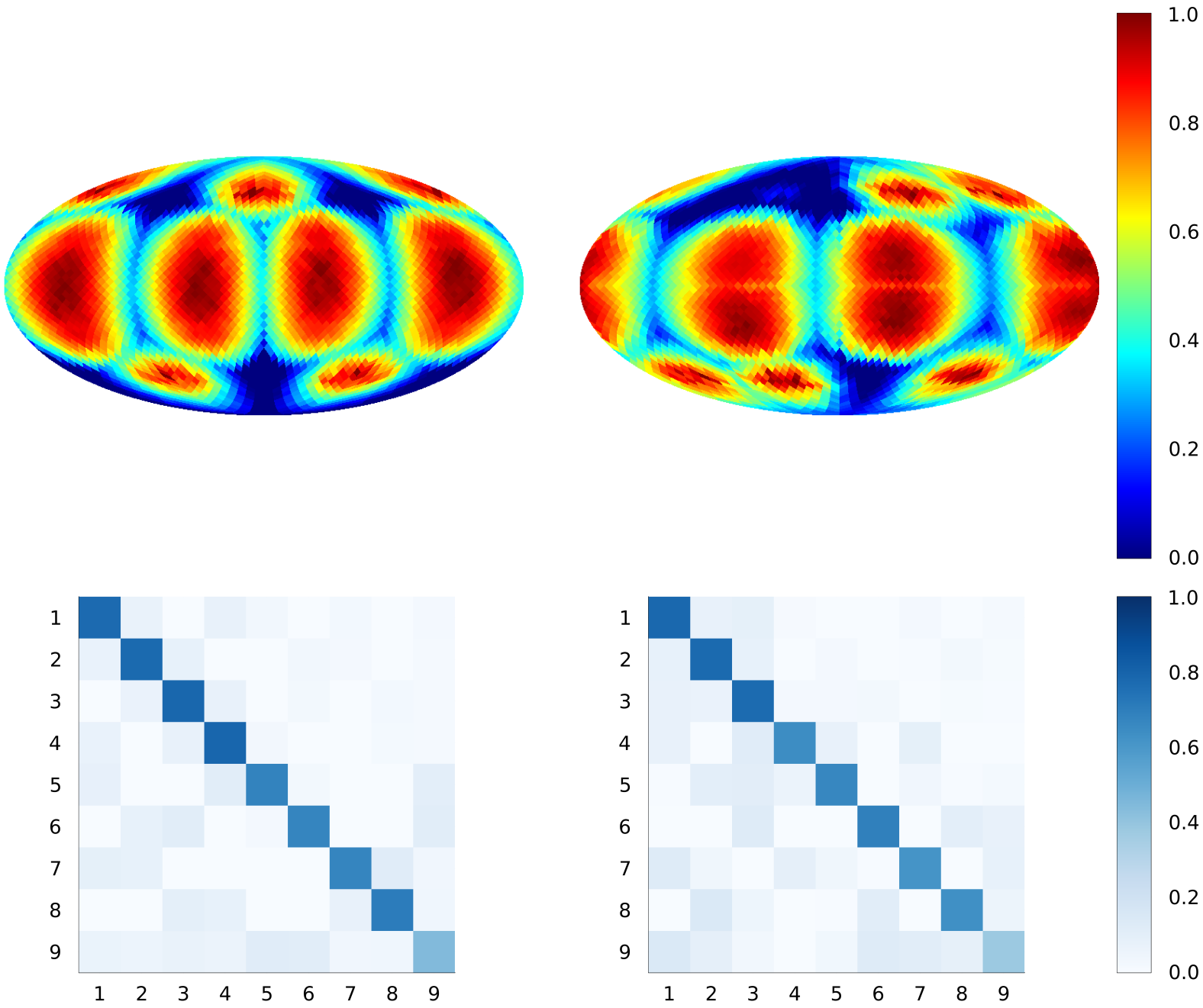}
  \caption{\textit{Upper left:}  Tropic of Cancer initialisation using 8 SEBA vectors computed from 12 eigenvectors from Figure \ref{fig:Eig_TC}.
 \textit{Upper right:} Equatorial initialisation using 8 SEBA vectors computed from 11 eigenvectors from Figure \ref{fig:Eig_EQ}.  A larger value indicates stronger inclusion in an almost-invariant set. \textit{Lower row, left to right:} Corresponding aggregated transition matrices arising from $P$ and the supports of the almost-invariant sets in the upper row.}  
    \label{fig:8AIs11_12}
\end{figure}
The 8 SEBA vectors in Figure \ref{fig:8AIs11_12} are more symmetric, and perhaps optimal in terms of almost-invariant set assignment, than the corresponding 8 SEBA vectors in the upper centre and right panels of Figure \ref{fig:8AIs}.

\section{Conclusions}

\bigskip

In the previous sections we set up a procedure to apply theoretical and numerical results from ergodic theory to the study of the dynamics of space debris. As a first application, we considered a simple realistic model for the motions of bodies in MEO; to study the orbits, we defined a  Poincaré map on the tangent bundle of a spherical section $\mathcal{S}$. 
We worked with a finite-dimensional approximation of the transfer operator $\mathcal{P}$ corresponding to the Poincar\'e map projected onto $\mathcal S$.
A (rather sophisticated) analysis of the properties of the spectrum of this stochastic matrix approximation $P$ and its eigenvectors identified a hierarchy of metastable substructures in $\mathcal S$. 
In particular, we showed it was possible to identify regions on $\mathcal{S}$ which are close to invariant for the projection  of many iterates of the Poincar\'e map onto $\mathcal{S}$: 
a trajectory observed in such a region has an elevated probability of being observed there again 205 inward crossings later. 
The number of eigenvectors used depended on the desired size of the metastable substructures;  more, smaller almost-invariant sets required more eigenvectors to explore finer spatial scales.

The method we propose can be generalised to sets of debris subjected to force fields and/or dissipative effects leading to equations of motion different from \eqref{motion_cartesian_coordinates}: for example, other terms for the effect of the Earth's oblateness can be included in the equations besides J2, or terms taking into account the solar pressure or, more generally, forces acting in the part of space in which the debris move, e.g. GEO or LEO.
Moreover, the equations of motion are not really necessary for the algorithm: the stochastic matrix at the core of the process can be computed also from time series based on datasets.

Our study proposes a new point of view in the study of the dynamics of ensembles of debris. The identification of collections of orbits that remain almost-invariant has, in our opinion, great potential for application to real problems in space flight and in the management of debris, such as, for example, detecting graveyard orbits. 

Our work in this area continues: the  spectral properties of the transfer operator not considered in this first paper will be investigated,  together with the use of other aspects of debris motions, e.g. symmetries, to optimise the detection of almost-invariant sets. The method will be generalised, as outlined above, to other force fields, in particular those leading to chaotic motions, and to time series extracted from existing datasets.

\newpage
\subsection*{Acknowledgements}
RDP is a member of GNFM (Gruppo Nazionale di Fisica Matematica) of INdAM (Istituto Nazionale di Alta Matematica \lq\lq Francesco Severi\rq\rq). RDP is grateful to Eric Hivon for his assistance in the HEALPix implementation. AMC and GF thank the Erd\H{o}s Center in Budapest for local support during the  ``Workshop on statistical properties of chaotic dynamics in and out of equilibrium'' held in August 2024 where this research was conceived. AMC is grateful for local hospitality during her May 2026 visit to the School of Mathematics and Statistics at UNSW Sydney, where the research was concluded.

\subsection*{Funding}
The research of  RDP was supported by \lq\lq Progetto Tisma\rq\rq, CUP F83C21000150001 PNR–MUR,  M4C2–Dalla ricerca all’impresa—1.1: Fondo per il Programma Nazionale della Ricerca (PNR) e Progetti di Ricerca di Rilevante Interesse Nazionale (PRIN). AMC was partially supported by GNFM-INDAM and by  SAFI3 Project (PNRR M4C1-I3.4 - CUP:  F87G24000360006). The research of GF was supported by an ARC Laureate Fellowship FL230100088 and partially supported by an ARC Discovery Project DP2101000357.

\appendix
\section{Derivation of the truncated gravitational potential \texorpdfstring{$U$}{U}}\label{appendix:U-derivation}
We derive the expression for the perturbed potential $U$ in \eqref{gravity_potential_cartesian_coordinates} under the assumption that the Earth is represented by an ellipsoid. This derivation follows the approach provided in \cite{Rimrott1989}. 

We consider an Earth-fixed frame with axes $OXYZ$ where $O$ is the centre of the equatorial plane and $Z$ the axis of symmetry. This frame represents a system of principal axes for the Earth. Let $\bm{r}=(X_r,Y_r,Z_r)$ be the position vector of a point outside the Earth and $\bm{s}=(X_s,Y_s,Z_s)$ the position of an Earth point. Let $\delta$ be the angle between the two vectors, i.e. 
\begin{equation}\label{cosdelta}
\cos\delta = \frac{\bm{r}\cdot\bm{s}}{rs} = \frac{X_rX_s + Y_r Y_s + Z_r Z_s}{r s}
\end{equation}
then 
\begin{equation*}
\|\bm{r}-\bm{s}\|^2= r^2 + s^2 -2 r s \cos\delta,
\end{equation*}
and 
 \begin{equation}\label{reciprocal_distance}
\frac{1}{\|\bm{r}-\bm{s}\|}= \frac{1}{r\sqrt{1 + \left(\dfrac{s}{r}\right)^2 -2 \dfrac{s}{r} \cos\delta}}. 
\end{equation}
Since $s<r$, we can write  \eqref{reciprocal_distance} as a series of powers of $s/r$: 
 \begin{equation}\label{reciprocal_distance_expansion}
\frac{1}{\|\bm{r}-\bm{s}\|}= \frac{1}{r} \left[1+\left(\frac{s}{r}\right)\cos\delta + \left(\frac{s}{r}\right)^2 \left(\frac{3}{2}\cos^2\delta-\frac{1}{2}\right)+\mathcal{O}\left(\frac{s}{r}\right)^3\right] 
\end{equation}
 Using the  direction cosines for $\bm{r}$
\begin{equation}\label{direction_cosines}
\cos\alpha=\frac{X_r}{r},\quad \cos\beta=\frac{Y_r}{r},\quad\cos\gamma=\frac{Z_r}{r}
\end{equation}
in \eqref{cosdelta}  we get
 \begin{equation}\label{cosdelta2}
\cos\delta = \frac{1}{s}\left({X_s\cos\alpha + Y_s\cos\beta + Z_s\cos\gamma}\right). 
\end{equation}
After cutting off  the terms of order higher than two   in\eqref{reciprocal_distance_expansion}, by using \eqref{cosdelta2} we can  approximate the potential $U$ defined in \eqref{gravitational_potential_Earth} with the truncated potential:

\begin{equation}\label{gravitational_potential_Earth2}
 U(\bm{r})= \frac{m_\text{S}\,\mathcal{G}}{r}\,\int_{V_\text{E}}\rho(\bm{s}) \left[1 -\frac{1}{2r^2} \left(X_s^2+Y_s^2+Z_s^2\right) + \frac{3}{2r^2} \left(X_s^2\cos^2\alpha+Y_s^2\cos^2\beta+Z_s^2\cos^2\gamma\right)\right]\ d^3\bm{s},  
\end{equation}
We used the fact that, due to symmetry properties of the domain,  the integrals over $V_\text{E}$ of the odd powers of $X_s,Y_s,Z_s$ vanish; the integrals of the mixed terms $X_sY_s,Y_sZ_s,X_sZ_s$ over $V_\text{E}$ vanish as well because $OXYZ$ is a system of principal axes for the Earth. 

By denoting the inertia moments of the Earth with respect to the principal axes as $A, B, C$,
\begin{equation*}
    A= \int_{V_\text{E}}\rho(\bm{s}) \left(Y_s^2+Z_s^2\right)\ d^3\bm{s}, \quad B= \int_{V_\text{E}}\rho(\bm{s}) \left(X_s^2+Z_s^2\right)\ d^3\bm{s}, \quad C= \int_{V_\text{E}}\rho(\bm{s}) \left(X_s^2+Y_s^2\right)\ d^3\bm{s},
\end{equation*}
 \eqref{gravitational_potential_Earth2} can be written as 
\begin{equation}\label{gravitational_potential_Earth3}
 U(\bm{r})= \frac{m_\text{S}\,M_\text{E}\,\mathcal{G}}{r}\left[1+\frac{A(1-3\cos^2\alpha)+B(1-3\cos^2\beta)+C(1-3\cos^2\gamma)}{2M_\text{E}r^2}\right].   
\end{equation} 
 Let $I_C$ be the inertia moment of the Earth with respect to the direction of $\bm{r}$:  
\begin{equation*}\label{IC}
    I_C= A \cos^2\alpha + B  \cos^2\beta + C \cos^2\gamma.
\end{equation*}
Equation \eqref{gravitational_potential_Earth3} becomes 
\begin{equation}\label{gravitational_potential_Earth4}
 U(\bm{r})= \frac{m_\text{S}\,M_\text{E}\,\mathcal{G}}{r}\left[1+\frac{A+B+C-3I_C}{2M_\text{E}r^2}\right].   
\end{equation}
We denote by  $\Phi\in[0,2\pi)$  the longitude (or \textit{right ascension}) and $\Psi\in(-\pi/2,\pi/2]$ for the latitude (or \textit{declination}) with respect to the polar axis  $Z$. The  direction cosines in \eqref{direction_cosines} can be written as
\begin{equation*}
\cos\alpha=\cos\Psi\cos\Phi,\quad \cos\beta=\cos\Psi\sin\Phi, \quad \cos\gamma=\sin\Psi.
\end{equation*}
Given the symmetry of the Earth, the inertia moments $A$ and $B$ are equal. We define the coefficient 
\begin{equation}\label{J2}
   J_2 = \frac{C-A}{M_\text{E}R_\text{E}^2}, 
\end{equation}
 known as \textit{second zonal harmonic coefficient}. From \eqref{gravitational_potential_Earth4}, we then get an equation for the second-order approximation of the gravitational potential:
\begin{eqnarray*}
    \label{U_Earth-fixed-frame}   U(\bm{r})&=&\frac{m_\text{S}\mu_\text{E}}{r}\left[1-\frac{J_2}{2}\left(\frac{R_\text{E}}{r}\right)^2(3\sin^2\Psi-1)\right]\\
     &=&  
\frac{m_\text{S}\mu_\text{E}}{r}\left[1-\frac{J_2}{2}\left(\frac{R_\text{E}}{r}\right)^2\left(3 \left(\frac{Z_r}{r}\right)^2-1\right)\right]
\end{eqnarray*}
with $\mu_\text{E}=\mathcal{G}M_\text{E}$.

   
\bibliographystyle{ieeetr}
\bibliography{bibliography}

\end{document}